\documentclass[11pt,reqno]{amsart}
\usepackage[T1]{fontenc}
\usepackage[utf8]{inputenc}
\usepackage{lmodern,amsfonts,amsmath,amssymb,amsthm,mathtools,enumerate}
\usepackage{microtype}
\usepackage[hidelinks]{hyperref}
\usepackage[nameinlink,noabbrev]{cleveref}
\allowdisplaybreaks
\makeatletter
\@namedef{subjclassname@2020}{Mathematics Subject Classification \textup{2020}}

\newsavebox{\@brx}
\newcommand{\llangle}[1][]{\savebox{\@brx}{\(\m@th{#1\langle}\)}%
  \mathopen{\copy\@brx\kern-0.5\wd\@brx\usebox{\@brx}}}
\newcommand{\rrangle}[1][]{\savebox{\@brx}{\(\m@th{#1\rangle}\)}%
  \mathclose{\copy\@brx\kern-0.5\wd\@brx\usebox{\@brx}}}

\makeatother

\newtheorem{theorem}{Theorem}[section]
\newtheorem{corollary}[theorem]{Corollary}
\newtheorem{lemma}[theorem]{Lemma}
\newtheorem{proposition}[theorem]{Proposition}

\theoremstyle{definition}

\newtheorem{definition}[theorem]{Definition}
\newtheorem{example}[theorem]{Example}
\newtheorem{remark}[theorem]{Remark}
\numberwithin{equation}{subsection}
\newtheorem*{ack}{Acknowledgement}

\newcommand{\Aut}{\operatorname{Aut}}
\newcommand{\Ext}{\operatorname{Ext}}
\newcommand{\Der}{\operatorname{Der}}
\newcommand{\Alex}{\operatorname{Alex}}
\newcommand{\Core}{\operatorname{Core}}
\newcommand{\Conj}{\operatorname{Conj}}
\newcommand{\id}{\operatorname{id}}
\newcommand{\Qnd}{\mathbf{Qnd}}
\newcommand{\cA}{\mathcal A}
\newcommand{\cB}{\mathcal B}
\newcommand{\cC}{\mathcal C}
\newcommand{\cJ}{\mathcal J}

\newcommand{\Z}{\mathbb Z}

\newcommand{\Hgp}{H^2_{\mathrm{gp}}}

\begin{document}
  \setcounter{section}{0}
  \title[Group and quandle cohomology
  with Beck-module coefficients]{Group and quandle cohomology
with Beck-module coefficients induced by group actions}
  \author{Deepanshi Saraf}

  \address{Statistics and Mathematics Unit (SMU), Theoretical Statistics and Mathematics Division, Indian Statistical Institute (ISI), 203, B. T. Road,  Kolkata, West Bengal, 700108, India.}
  \email{saraf.deepanshi@gmail.com}



\begin{abstract}
	Quandle cohomology provides cocycle invariants of knots and
	knotted surfaces, motivating the construction of explicit
	cocycles from group cohomology. In this paper, we construct
	homogeneous Beck modules from prescribed actions on the
	coefficients and use them to define natural comparisons
	between group and quandle cohomology. For groups with
	operators, the comparison is defined in every positive degree
	and agrees in degree two with the map obtained from
	equivariant extensions. When the base group is abelian,
	we extend Nosaka's cubical construction to strictly invariant
	cochains with compatible coefficient actions. We prove that
	its induced map factors through the full equivariant
	comparison for every operator group. We also give explicit
	degree-two formulas for core and power-conjugation quandles
	and express Kabaya's conjugation comparison in Beck-module
	coordinates. For a finite nonabelian group $G$, we exhibit a nonzero
	degree-three comparison class with coefficients in the Beck
	module induced by a nontrivial indecomposable $G$-module.
\end{abstract}

  \maketitle

\section{Introduction}

Quandles were introduced independently by Joyce and Matveev in the study of knots \cite{MR0638121,MR0672410}, and their cohomology subsequently provided state-sum invariants of knots and knotted surfaces \cite{MR1990571}. Constructing explicit quandle cocycles, however, remains a difficult problem. For quandles arising from groups, it is natural to ask whether group cohomology, with its established computational methods and extension theory, can be used to construct quandle cocycles while retaining the underlying group action on the coefficients.

Several results address this question in particular settings. Mochizuki constructed explicit cocycles for finite Alexander quandles \cite{MR2135551}, while Inoue and Kabaya established connections between quandle and group-theoretic chain constructions \cite{MR3226796,MR2988494}. Ishii, Iwakiri, Jang and Oshiro introduced families of quandles associated with group actions in the study of handlebody-knots \cite{MR3275740}. For a right $\mathbb Z[K]$-module $M$, Nosaka constructed an explicit cubical map in every degree from $K$-invariant group cochains of $M$ with trivial coefficients to quandle cochains of the associated quandle $M\times K$ \cite{MR3084434}. Further comparisons through relative group homology were developed by Inoue \cite{arXiv:2607.00701v2}.

A complementary approach arises from extension theory and nontrivial coefficient structures. Jackson developed the theory of quandle modules and abelian extensions in the sense of Beck \cite{MR2155522}, while nontrivial coefficient actions were studied in \cite{MR1994219,MR2166720,MR2275090}. Bardakov and Singh established degree-two comparisons between group and quandle cohomology for core and conjugation quandles \cite{MR4282648}, and Bae, Carter and Kim obtained a related comparison for central group extensions and generalized Alexander quandles defined by inner automorphisms \cite{MR4203539}. Group cohomology is a derived functor in the coefficient module
\cite{MR0672956}, while Szymik identifies ordinary quandle cohomology
with Quillen cohomology, with a degree shift \cite{MR3937311}.
These derived descriptions motivate comparisons that transfer
cohomological information between groups and their associated
quandles.

Classical abelian quandle extensions and their relation to cocycle knot
invariants are studied in
\cite{MR2008876}.
Broader background on the algebraic structures associated with the
Yang--Baxter equation is provided by the forthcoming monograph
\cite{BardakovElhamdadiSingh2027}.

The role of these coefficients is already apparent in the conjugation quandle. Let $A$ be a left $G$-module and let $E_c=A\times_c G$ be the extension determined by a normalized group $2$-cocycle $c$. Conjugation in $E_c$ is given by
$$
(a,x)*(b,y)=
\bigl(
y^{-1}\cdot a+y^{-1}\cdot(x\cdot b-b)
+\gamma_c(x,y),\,y^{-1}xy
\bigr).
$$
The two linear maps on the fibre depend only on the prescribed
$G$-action and define a Beck module over $\operatorname{Conj}(G)$.
Passing to a crossed product determined by a group $2$-cocycle
adds a constant term determined by that cocycle. Thus the
coefficient operators arise directly from the group construction;
the term involving $b$ can persist even for a split extension.

The main constructions of this paper concern higher-degree comparisons
with prescribed, possibly nontrivial, coefficient actions. They are as follows.
\begin{enumerate}
\item \textbf{Kabaya's comparison in Beck-module coordinates.}
Theorem~\ref{thm:conj-higher-comparison} expresses Kabaya's
comparison with local coefficients
\cite[\S5A and \S8D]{MR2988494}
in the induced Beck-module convention and identifies its
degree-two component with the extension comparison.
Example~\ref{ex:nonzero-degree-three-nontrivial-coefficients}
exhibits a nonzero degree-three image with nontrivial
indecomposable coefficients.
\item \textbf{A comparison from the cohomology of groups with operators.}
Theorem~\ref{thm:derived-comparison} constructs a unique natural family
$$
  \Xi_{\rho,u}^{\,n}\colon
  H_K^n(G;A)\longrightarrow H_{Q,+}^n(X_\rho;\mathcal A_{\rho,u}),
  \qquad n\geq1,
$$
extending the map on equivariant derivations and commuting with
connecting homomorphisms. Proposition~\ref{prop:derived-degree-two}
identifies its degree-two component with the comparison arising from
extensions equipped with coherent operator-group actions.
\item \textbf{An explicit cubical formula and its agreement with the
derived comparison.}
For an abelian base group, Theorem~\ref{thm:strict-invariant-cube}
extends Nosaka's construction to strictly invariant group cochains with
compatible coefficient actions. Proposition~\ref{prop:strict-derived-agreement}
proves, for every operator group, that
\[
  \Xi_{\rho,u}^{\,n}\circ j_B^n
  =\mathcal N_{M,K,B}^{\,n},\qquad n\geq1.
\]
The agreement follows from a general principle for natural strict
cochain maps on arbitrary groups with operators. The abelian hypothesis
is needed for the explicit cube, rather than for that principle.
Under the finite-group averaging hypothesis of
Corollary~\ref{cor:finite-operator-comparison}, the maps $j_B^n$ are isomorphisms.
\end{enumerate}

The degree-two results provide the extension-theoretic foundation for
these constructions. Theorems~\ref{thm:core} and
\ref{thm:n-conj}, together with
Proposition~\ref{prop:n-conj-realization}, extend the comparisons of
\cite[Theorems~10.2--10.3]{MR4282648} and
\cite[Theorem~7.1]{MR1990571} to prescribed module actions and
all integer conjugation exponents. They identify the resulting 
quandle extensions with the corresponding quandles of crossed-product
group extensions.

Section \ref{Preliminaries} fixes the conventions. Section \ref{Degree-two comparisons} establishes the
degree-two comparisons and their naturality, and Section \ref{all-degree conjugation comparison}
gives the higher-degree conjugation construction. Section \ref{Automorphism lifts and generalized Alexander families}
treats automorphism lifts and coherent families of generalized
Alexander quandles. Section \ref{Higher equivariant comparisons} develops the derived comparison,
the explicit cube formula, and their agreement.
\medskip

\section{Preliminaries}\label{Preliminaries}
\subsection{Group cohomology and crossed-product extensions}
  Throughout, $G$ is a group and $A$ is an abelian group, written
additively. A left $G$-module structure on $A$ is a homomorphism $\mu\colon G\longrightarrow \operatorname{Aut}(A),
\text{ defined as } \mu(g)(a)=g\cdot a.$

\begin{definition}\label{def:group-h2}
  Let $C^1_{\mathrm{gp}}(G;A)$ be the abelian group of maps $v\colon G\to A$ such
  that $v(1)=0$. A normalized group $2$-cocycle is a map
  $c\colon G\times G\to A$ such that $c(1,g)=c(g,1)=0$ and
  \begin{eqnarray}
    c(g,h)+c(gh,k)
    &=&g\cdot c(h,k)+c(g,hk)
    \label{eq:group-cocycle}
  \end{eqnarray}
  for all $g,h,k\in G$. The group of normalized $2$-cocycles is denoted
  by $Z^2_{\mathrm{gp}}(G;A)$. For $v\in C^1_{\mathrm{gp}}(G;A)$, define
  \begin{eqnarray}
    (\delta_Gv)(g,h)
    &=&v(g)+g\cdot v(h)-v(gh).
    \label{eq:group-coboundary}
  \end{eqnarray}
  Then $  B^2_{\mathrm{gp}}(G;A)=\{\delta_Gv:v\in C^1_{\mathrm{gp}}(G;A)\}
  \subseteq Z^2_{\mathrm{gp}}(G;A),$  and the second group cohomology group is
  \begin{eqnarray}
    H^2_{\mathrm{gp}}(G;A)
    &=&Z^2_{\mathrm{gp}}(G;A)/B^2_{\mathrm{gp}}(G;A).
    \label{eq:group-h2}
  \end{eqnarray}
\end{definition}

For $c\in Z^2_{\mathrm{gp}}(G;A)$, let $E_c=A\times_cG$ be the set
$A\times G$ with multiplication
\begin{eqnarray}
  (a,g)(b,h)
  &=&\bigl(a+g\cdot b+c(g,h),gh\bigr).
  \label{eq:crossed-product}
\end{eqnarray}
It is a group and fits into the extension
\begin{eqnarray}
  1\longrightarrow A
  \xrightarrow{a\mapsto(a,1)}E_c
  \xrightarrow{(a,g)\mapsto g}G
  \longrightarrow1.
  \label{eq:group-extension}
\end{eqnarray}
The conjugation action of $G$ on the kernel is the prescribed action
$\mu$.

An extension of $G$ by $A$ realizing $\mu$ is a short exact sequence
\begin{eqnarray}
  \mathcal E\colon\quad
  1\longrightarrow A\xrightarrow{\iota}E\xrightarrow{p}G
  \longrightarrow1
  \label{eq:abstract-group-extension}
\end{eqnarray}
such that $e\iota(a)e^{-1}=\iota(g\cdot a)$ for every $g\in G$, $a\in A$, and $e\in p^{-1}(g)$. This condition is independent of
the choice of $e\in p^{-1}(g)$ because $A$ is abelian.

Two such extensions
$\mathcal E$ and $\mathcal E'$ are equivalent if there is a group
isomorphism $F\colon E\to E'$ such that
$F\circ\iota=\iota'$ and $p'\circ F=p$. Thus an equivalence induces
the identity on both $A$ and $G$. Denote the set of equivalence classes
of such extensions by $\mathfrak{Ext}_{\mu}(G,A)$.

\begin{theorem}
  \label{thm:group-extension-classification}
  With Baer sum, $\mathfrak{Ext}_{\mu}(G,A)$ is an abelian group, and
  there is a natural isomorphism
  \begin{eqnarray}
    \mathfrak{Ext}_{\mu}(G,A)
    &\cong&H^2_{\mathrm{gp}}(G;A).
    \label{eq:group-extension-classification}
  \end{eqnarray}
  If $s\colon G\to E$ is a normalized section, that is, $s(1)=1_E$, then
  the class of $\mathcal E$ is represented by the unique normalized
  factor set $c_s\colon G\times G\to A$ determined by
  \begin{eqnarray}
    s(g)s(h)
    &=&\iota\bigl(c_s(g,h)\bigr)s(gh).
    \label{eq:factor-set}
  \end{eqnarray}
  Conversely, the class $[c]\in H^2_{\mathrm{gp}}(G;A)$ is represented
  by the crossed product $E_c$ defined in
  \eqref{eq:crossed-product}. The zero cohomology class corresponds
  precisely to the split extension.
\end{theorem}

This is the standard classification of extensions with prescribed
abelian kernel; see
\cite[Chapter~IV, Section~3, pp.~91--96]{MR0672956} or
\cite[Classification Theorem~6.6.3]{MR1269324}.

\begin{remark}
  Suppose that $G$ and $A$ are abelian groups and that the action of $G$
  on $A$ is trivial. Set

  $$
  Z^2_{\mathrm{gp}}(G;A)_{\mathrm{sym}}
  =
  \left\{
  c\in Z^2_{\mathrm{gp}}(G;A):
  c(g,h)=c(h,g)\text{ for all }g,h\in G
  \right\}.
  $$

  The crossed product $E_c$ is abelian if and only if $c$ is symmetric.
  Moreover, every group coboundary is symmetric when the action is
  trivial. Hence
  $B^2_{\mathrm{gp}}(G;A)\subseteq
  Z^2_{\mathrm{gp}}(G;A)_{\mathrm{sym}}$, and
  \begin{eqnarray}
    \Ext^1_{\Z}(G,A)
    &\cong&
    H^2_{\mathrm{gp}}(G;A)_{\mathrm{sym}}
    :=
    \frac{Z^2_{\mathrm{gp}}(G;A)_{\mathrm{sym}}}
    {B^2_{\mathrm{gp}}(G;A)}.
    \label{eq:ext1-symmetric}
  \end{eqnarray}
  In particular,
  $H^2_{\mathrm{gp}}(G;A)_{\mathrm{sym}}$ is canonically a subgroup of
  $H^2_{\mathrm{gp}}(G;A)$. The group $\Ext^1_{\Z}(G,A)$ classifies
  short exact sequences
  $0\longrightarrow A\longrightarrow E\longrightarrow G\longrightarrow0$
  in the category of abelian groups. See
  \cite[Theorem~3.4.3]{MR1269324} and \cite[Section~15]{MR0020996}.
  Thus an extension with abelian kernel need not have an abelian middle
  group.
\end{remark}
\noindent
\textbf{Normalized group cochains in arbitrary degree.}
For $m\geq1$, let
$$
C_{\mathrm{gp}}^m(G;A):=\left\{f:G^m\to A:f(g_1,\ldots,g_m)=0
\text{ whenever some }g_i=1_G
\right\},
$$
and put $C_{\mathrm{gp}}^0(G;A):=A$.
For $m\geq1$, the differential is
\begin{equation}\label{eq:group-differential}
  \begin{aligned}
    (\delta_G^m f)(g_1,\ldots,g_{m+1})
    ={}&g_1\cdot f(g_2,\ldots,g_{m+1})
    +\sum_{i=1}^{m}(-1)^i
    f(g_1,\ldots,g_i g_{i+1},\ldots,g_{m+1})\\
    &+(-1)^{m+1}f(g_1,\ldots,g_m).
  \end{aligned}
\end{equation}
In degree zero, $(\delta_G^0a)(g)=g\cdot a-a$.
The degree-one formula agrees with
\eqref{eq:group-coboundary}, and the equation
$\delta_G^2c=0$ is precisely
\eqref{eq:group-cocycle}.
We omit the degree superscript on $\delta_G$ when it is
clear from the context.

Write $Z_{\mathrm{gp}}^m(G;A):=\ker\delta_G^m
~ \text{ for } m\geq0,$
and put
$B_{\mathrm{gp}}^0(G;A):=0,~ B_{\mathrm{gp}}^m(G;A):=\operatorname{im}\delta_G^{m-1}
\text{ for } m\geq1.$
Ordinary group cohomology is
\begin{equation}\label{eq:ordinary-group-cohomology}
  H_{\mathrm{gp}}^m(G;A)
  :=H^m\!\left(C_{\mathrm{gp}}^\bullet(G;A)\right)=
  Z_{\mathrm{gp}}^m(G;A)/B_{\mathrm{gp}}^m(G;A),
  \qquad m\geq0.
\end{equation}
In particular,
\begin{equation}\label{eq:group-derivations}
  \operatorname{Der}(G,A)
  =Z_{\mathrm{gp}}^1(G;A)=\left\{ z:G\to A:z(gh)=z(g)+g\cdot z(h) \text{ for all }g,h\in G
  \right\}.
\end{equation}
Thus ordinary $H_{\mathrm{gp}}^1(G;A)$ is the quotient
of $\operatorname{Der}(G,A)$ by the principal derivations
$g\mapsto g\cdot a-a$.

We also use the positive-degree truncation
$C_{\mathrm{gp}}^{\geq1}(G;A)$, obtained by replacing the
degree-zero term by zero and retaining all positive-degree
terms and differentials. Consequently,
\begin{equation}\label{eq:positive-group-cohomology}
  H^m\!\left(C_{\mathrm{gp}}^{\geq1}(G;A)\right)
  = \begin{cases}
    \operatorname{Der}(G,A), & m=1,\\
    H_{\mathrm{gp}}^m(G;A), & m\geq2.
  \end{cases}
\end{equation}
\medskip
\subsection{Group-derived quandles}\label{quandles}
  \begin{definition}
  A \textit{quandle} is a set $X$ with a binary operation $*$ such that:
\begin{enumerate}
  \item $x*x=x$ for all $x\in X$;
  \item every right translation $R_y(x)=x*y$ is bijective;
  \item $(x*y)*z=(x*z)*(y*z)$ for all $x,y,z\in X$.
\end{enumerate}
\end{definition}

\begin{example}
  Let $G$ be a group. The following constructions define quandles
  on the underlying set of $G$.
  \begin{enumerate}
    \item
    For $\varphi\in\Aut(G)$, the \emph{generalized Alexander quandle}
    $\Alex(G,\varphi)$ has operation $x*_{\varphi}y=\varphi(xy^{-1})y
    $ for all $ x,y\in G.$

    \item
    The \emph{core quandle}, $\Core(G)$, has operation $  x*_{\mathrm C}y=yx^{-1}y
    $ for all $ x,y\in G.$

    \item
    For $n\in\mathbb Z$, the \emph{$n$-conjugation quandle}
    $\Conj_n(G)$ has operation $x*_ny=y^{-n}xy^n
    $ for all $ x,y\in G.$
    In particular, $\Conj_1(G)=\Conj(G)$ is the conjugation
    quandle of $G$.
  \end{enumerate}
\end{example}

These standard constructions are discussed in
\cite{MR0638121,MR0672410,MR4282648} and are functorial: a group homomorphism
$f\colon G\to H$ induces quandle homomorphisms
$$
\Core(f)\colon\Core(G)\to\Core(H),
\qquad
\Conj_n(f)\colon\Conj_n(G)\to\Conj_n(H).
$$
For generalized Alexander quandles the corresponding statement holds
for a morphism of groups with automorphism,
$f\varphi=\psi f$, giving
$\Alex(f)\colon\Alex(G,\varphi)\to\Alex(H,\psi)$.

Let $F(x,y)$ be the free group on two generators. By a
\emph{universal group-word quandle functor} we mean a functor
$Q_w\colon\mathrm{Grp}\to\mathrm{Qnd}$ determined by a single word
$w\in F(x,y)$ such that, for every group $G$, its underlying set is $G$
and its operation is $g*h=w(g,h)$. On group homomorphisms the functor
uses the same underlying map; preservation of the operation follows
from preservation of word evaluation.
By \cite[Proposition~3.1]{MR4406425}, also recalled in
\cite[Proposition~8.1]{MR4282648}, the possible words are
\begin{equation}\label{eq:word-classification}
  w(x,y)=yx^{-1}y
  \qquad\text{or}\qquad
  w(x,y)=y^{-n}xy^n\quad(n\in\mathbb Z).
\end{equation}
The case $n=0$ gives the trivial operation $g*h=g$.
Thus the core and power-conjugation constructions exhaust these
functors. The generalized Alexander construction also depends on a
chosen automorphism, so it is a functor on groups equipped with that
additional operator data.

\medskip
\subsection{Beck modules and quandle cohomology}

  Let $X$ be a fixed quandle.  A Beck module \cite{MR2616383} over $X$ is an abelian
  group object in the slice category $\Qnd/X$.  We use the following
  explicit description; see \cite{MR2155522,MR4881590, MR3937918}.

  \begin{definition}\label{def:beck-module}
    A \textit{Beck module} over $X$ consists of abelian groups $A_x$ for
    $x\in X$, homomorphisms
    $$
    \alpha_{x,y}\colon A_x\longrightarrow A_{x*y},
    \qquad
    \beta_{x,y}\colon A_y\longrightarrow A_{x*y},
    $$
    with each $\alpha_{x,y}$ invertible, and the identities
    \begin{align}
      \alpha_{x*y,z}\alpha_{x,y}
      &=\alpha_{x*z,y*z}\alpha_{x,z},
      \label{eq:module1}\\
      \alpha_{x*y,z}\beta_{x,y}
      &=\beta_{x*z,y*z}\alpha_{y,z},
      \label{eq:module2}\\
      \beta_{x*y,z}
      &=\alpha_{x*z,y*z}\beta_{x,z}
      +\beta_{x*z,y*z}\beta_{y,z},
      \label{eq:module3}\\
      \alpha_{x,x}+\beta_{x,x}
      &=\id_{A_x}.
      \label{eq:module4}
    \end{align}
    The module is \textit{homogeneous} if all $A_x$ are isomorphic.
  \end{definition}

  Equivalently, the operation
  \begin{equation}\label{eq:beck-semidirect}
    (a,x)*(b,y)
    =\bigl(\alpha_{x,y}(a)+\beta_{x,y}(b),x*y\bigr)
  \end{equation}
  makes $ \cA\rtimes X=\{(a,x):a\in A_x,\ x\in X\}$ into a quandle, and the projection $\cA\rtimes X\to X$ with its
  fiberwise group operations is an abelian group object in $\Qnd/X$.

\begin{definition}\label{def:beck-cocycle}
  Let $\cA=(A_x,\alpha_{x,y},\beta_{x,y})$ be a Beck module over
  $X$. Define the groups of $1$-cochains and normalized
  $2$-cochains, respectively, by
  $ C_Q^1(X;\cA):=\prod_{x\in X}A_x$
  and
  $C_Q^2(X;\mathcal A)=\left\{\sigma\in\prod_{(x,y)\in X^2}A_{x*y}:
  \sigma(x,x)=0\text{ for every }x\in X\right\}.$
  A \textit{quandle $2$-cocycle with coefficients in $\cA$} is an
  element $\sigma\in C_Q^2(X;\cA)$ satisfying
  \begin{eqnarray}
    \sigma(x*y,z)
    +\alpha_{x*y,z}(\sigma(x,y))
    &=&
    \alpha_{x*z,y*z}(\sigma(x,z))
    +\sigma(x*z,y*z)+\beta_{x*z,y*z}(\sigma(y,z))
    \label{eq:quandle-cocycle}
  \end{eqnarray}
  for all $x,y,z\in X$. The subgroup of all quandle $2$-cocycles
  is denoted by $Z_Q^2(X;\cA)\subseteq C_Q^2(X;\cA).$

  For a $1$-cochain $v=(v_x)_{x\in X}\in C_Q^1(X;\cA)$, define
  its coboundary by
  \begin{eqnarray}
    (\delta_Qv)_{x,y}
    &=& \alpha_{x,y}(v_x)+\beta_{x,y}(v_y)-v_{x*y}.
    \label{eq:quandle-coboundary}
  \end{eqnarray}
  The identity
  $\alpha_{x,x}+\beta_{x,x}=\id_{A_x}$ gives $(\delta_Qv)_{x,x}=0.$ Furthermore, a direct calculation using
  \eqref{eq:module1}--\eqref{eq:module3} shows that
  $\delta_Qv$ satisfies \eqref{eq:quandle-cocycle}. Therefore,
  $$
  B_Q^2(X;\cA):=  \operatorname{im}
  \bigl(  \delta_Q:C_Q^1(X;\cA)\longrightarrow Z_Q^2(X;\cA) \bigr)
  $$
  is a subgroup of $Z_Q^2(X;\cA)$. The second quandle cohomology
  group of $X$ with coefficients in $\cA$ is defined by
  $$
  H_Q^2(X;\cA):=  Z_Q^2(X;\cA)/B_Q^2(X;\cA).
  $$
  Two quandle $2$-cocycles $\sigma$ and $\tau$ are
  \textit{cohomologous} if $\tau-\sigma=\delta_Qv$ for some $v\in C_Q^1(X;\cA)$.
\end{definition}

\begin{lemma}\label{lem:affine}
Let $X$ be a quandle, let $(A_x)_{x\in X}$ be a family of
abelian groups, and let
$\alpha_{x,y}\colon A_x\to A_{x*y}$ and
$\beta_{x,y}\colon A_y\to A_{x*y}$ be homomorphisms with
$\alpha_{x,y}$ invertible. For elements $\sigma(x,y)\in A_{x*y}$,
define
\begin{equation}\label{eq:affine-operation}
  (a,x)*(b,y)=
  \bigl(\alpha_{x,y}(a)+\beta_{x,y}(b)+\sigma(x,y),x*y\bigr).
\end{equation}
This operation makes $\coprod_{x\in X}(A_x\times\{x\})$ a
quandle if and only if $(A_x,\alpha_{x,y},\beta_{x,y})$ is a
Beck module and $\sigma$ is a normalized quandle $2$-cocycle.
Replacing the section $(0,x)$ by $(v(x),x)$ replaces the factor
set by $\sigma+\delta_Qv$.
\end{lemma}
\begin{proof}
For fixed $(b,y)$ and prescribed output $(d,z)$, the equation
$(a,x)*(b,y)=(d,z)$ has the unique solution
$$
x=R_y^{-1}(z),\qquad a=\alpha_{x,y}^{-1}\bigl(d-\beta_{x,y}(b)-\sigma(x,y)\bigr).
$$
Thus every right translation is bijective. The idempotency equation
is
$$
\bigl(\alpha_{x,x}+\beta_{x,x}-\id_{A_x}\bigr)(a)
+\sigma(x,x)=0, ~ \text{ for } a\in A_x,
$$
which is equivalent to the stated diagonal identities.
For $a\in A_x$, $b\in A_y$ and $d\in A_z$, the difference of
the fibre coordinates in self-distributivity is
\begin{align*}
  &\bigl(\alpha_{x*y,z}\alpha_{x,y}
  -\alpha_{x*z,y*z}\alpha_{x,z}\bigr)(a)
  +\bigl(\alpha_{x*y,z}\beta_{x,y}
  -\beta_{x*z,y*z}\alpha_{y,z}\bigr)(b)
  \\
  &+\bigl(\beta_{x*y,z}
  -\alpha_{x*z,y*z}\beta_{x,z}
  -\beta_{x*z,y*z}\beta_{y,z}\bigr)(d)\\
  &+\sigma(x*y,z)+\alpha_{x*y,z}\sigma(x,y)
  -\alpha_{x*z,y*z}\sigma(x,z)
  -\sigma(x*z,y*z)-\beta_{x*z,y*z}\sigma(y,z).
\end{align*}
All terms lie in $A_{(x*y)*z}=A_{(x*z)*(y*z)}$.
Setting $a=b=d=0$ gives the cocycle identity; varying one variable
at a time gives the three Beck-module identities. Conversely, those
identities make this expression zero. Finally, the factor set for
the section $x\mapsto(v(x),x)$ is
$$
\sigma(x,y)+\alpha_{x,y}v(x)+\beta_{x,y}v(y)-v(x*y)
=\sigma(x,y)+(\delta_Qv)(x,y).
$$
\end{proof}

\begin{definition}\label{def:beck-extension}
  An \textit{extension of $X$ by $\cA$} consists of a surjective
  quandle homomorphism $p:E\twoheadrightarrow X$
  together with, for each $x\in X$, a simply transitive left action
  of $A_x$ on the fibre $E_x:=p^{-1}(x),$ satisfying
  $$(a\cdot e)*(b\cdot f)=  \bigl(\alpha_{x,y}(a)+\beta_{x,y}(b)\bigr)  \cdot(e*f),
  $$
  for $e\in E_x$, $f\in E_y$, $a\in A_x$, and $b\in A_y$.

  Two extensions $p:E\to X$ and $p':E'\to X$ by $\cA$ are
  \textit{equivalent} if there exists a quandle isomorphism
  $F:E\to E'$ such that $ p'F=p$  and $ F(a\cdot e)=a\cdot F(e)$
  for every $x\in X$, $a\in A_x$, and $e\in E_x$.

  An extension is called \textit{split} if it admits a quandle
  homomorphism $s:X\to E$ satisfying $p s=\id_X$.
\end{definition}

For $\sigma\in Z_Q^2(X;\mathcal A)$, let $E_\sigma$ denote
$\coprod_{x\in X}(A_x\times\{x\})$ with the affine operation
\eqref{eq:affine-operation}. Its projection to $X$, together with
$c\cdot(a,x)=(c+a,x)$, is an extension by $\mathcal A$.

\begin{theorem}\cite[Propositions~3.2 and~3.5, Theorem~3.6]{MR2155522}
  Let $X$ be a quandle and let $\cA$ be a Beck module over $X$.
  Then there is a bijection
  $$
  H_Q^2(X;\cA)\cong \operatorname{Ext}_Q(X;\cA),
  $$
  where $\operatorname{Ext}_Q(X;\cA)$ denotes the set of equivalence
  classes of extensions of $X$ by $\cA$. Under this bijection, the
  zero cohomology class corresponds precisely to the split extensions.
\end{theorem}

      For $m\geq1$, let $C_Q^m(X;\cA)$ be the group of assignments
$F(x_1,\ldots,x_m)\in A_{x_1*\cdots*x_m}$
that vanish whenever $x_i=x_{i+1}$ for some $i$, where iterated
quandle products are left-associated. These are the normalized
quandle cochains of \cite[\S5]{arXiv:math/0411055}.
We use their positive-degree truncation
$C_{Q,+}^\bullet(X;\cA)$, with $C_{Q,+}^0(X;\cA)=0$ and
$C_{Q,+}^m(X;\cA)=C_Q^m(X;\cA)$ for $m\geq1$.
Its differential is given below, and we put
\begin{equation}\label{eq:positive-quandle-cohomology}
  H_{Q,+}^m(X;\cA):=H^m(C_{Q,+}^\bullet(X;\cA)),\qquad m\geq1.
\end{equation}
Thus
$$
  H_{Q,+}^1(X;\cA)=Z_Q^1(X;\cA)=\ker\delta_Q^1,
  \qquad
  H_{Q,+}^m(X;\cA)\cong H_Q^m(X;\cA)\quad(m\geq2),
$$
where the latter is Jackson's quandle cohomology.
In degree one the elements are precisely the families $(v_x)_{x\in X}$
such that
$v_{x*y}=\alpha_{x,y}(v_x)+\beta_{x,y}(v_y)$ for $x,y\in X$.
No quotient by principal quandle derivations is taken.
All comparison families and connecting homomorphisms in positive
degrees use $H_{Q,+}^\bullet$. In fixed degrees at least two we also
use $H_Q^m$ through the displayed canonical identification.

For $\mathbf x=(x_1,\ldots,x_{m+1})$, put
      $$
      \begin{aligned}
        \mathbf x_{\widehat i}
        &=(x_1,\ldots,\widehat{x_i},\ldots,x_{m+1}),\\
        \mathbf x_{*i}
        &=(x_1*x_i,\ldots,x_{i-1}*x_i,x_{i+1},\ldots,x_{m+1}),\\
        D_i&=x_1*\cdots*x_{i-1}*x_{i+1}*\cdots*x_{m+1},\\
        E_i&=x_i*x_{i+1}*\cdots*x_{m+1},
      \end{aligned}
      $$
      where every iterated quandle product is left-associated. For $F\in C_Q^m(X;\cA)$, the differential is
      \begin{equation}\label{eq:higher-beck-differential}
\begin{aligned}
  (\delta_Q^mF)(\mathbf x)
  =(-1)^m\Bigg\{\sum_{i=2}^{m+1}(-1)^i
    \bigl(F(\mathbf x_{*i})
    -\alpha_{D_i,E_i}F(\mathbf x_{\widehat i})\bigr)-\beta_{D_2,E_2}F(x_2,\ldots,x_{m+1})\Bigg\}.
\end{aligned}
\end{equation}
    For $m=1$, formula \eqref{eq:higher-beck-differential}
    recovers \eqref{eq:quandle-coboundary}.
    For $m=2$, the equation $\delta_Q^2F=0$ is precisely
    the cocycle identity \eqref{eq:quandle-cocycle}.

\begin{remark}
	After translating Jackson's coefficient maps to $\alpha$ and $\beta$,
	our differential is $\delta_Q^m=(-1)^{m+1}d_J^m$.
	Jackson's Theorem~5.2 and the quandle specialization at the end of
	\cite[\S5]{arXiv:math/0411055} therefore give preservation of
	normalization and $\delta_Q^{m+1}\delta_Q^m=0$; see also
	\cite[Lemma~4.2]{MR1994219} for the homogeneous rack complex.
	The degreewise maps
	$S^m=(-1)^{\binom{m-1}{2}}\id$ satisfy
	$\delta_Q^m S^m=S^{m+1}d_J^m$, so the two positive complexes
	have the same cohomology.
\end{remark}

\begin{proposition}
	\label{prop:normalized-beck-complex}
	Let $X$ be a quandle and let $\mathcal A$ be a Beck module over $X$.
	Let $C_{R,+}^\bullet(X;\mathcal A)$ be the positive complex of all
	tuple cochains with differential \eqref{eq:higher-beck-differential},
	and set
	$$
	C_{R,+}^0(X;\mathcal A)=0,
	\qquad
	C_{D,+}^\bullet(X;\mathcal A):=C_{R,+}^\bullet(X;\mathcal A)/C_{Q,+}^\bullet(X;\mathcal A).
	$$
	The inclusion $C_{Q,+}^\bullet\hookrightarrow C_{R,+}^\bullet$
	admits a cochain retraction $	\vartheta_{\mathcal A}^{\,\bullet}\colon
	C_{R,+}^\bullet(X;\mathcal A)
	\longrightarrow C_{Q,+}^\bullet(X;\mathcal A),$	natural in $\mathcal A$. Consequently,
	$$
	H_{R,+}^n(X;\mathcal A)
	\cong H_{Q,+}^n(X;\mathcal A)\oplus H_{D,+}^n(X;\mathcal A) \qquad
	n\geq1,
	$$
	where $H_{R,+}^n$ and $H_{D,+}^n$ denote the cohomology of the
	corresponding complexes.
\end{proposition}

\begin{proof}
	Write $x\mathbin{\bar *}y=R_y^{-1}(x)$.
	The coordinate change
	$$
	(x_1,\ldots,x_n)\longmapsto(e_1,\ldots,e_n),
	\qquad e_i=x_i*\cdots*x_n,
	$$
	with left-associated products is bijective and satisfies
	$x_i=x_{i+1}$ if and only if $e_i=e_{i+1}$.
	It identifies $C_{R,+}^n(X;\mathcal A)$ with
	$\widetilde C^n:=\prod_{\mathbf e\in X^n}A_{e_1}$.
	
	For $\mathbf e=(e_1,\ldots,e_{n+1})$, put $\mathbf e_{\widehat i}=(e_1,\ldots,\widehat e_i,\ldots,e_{n+1}), \text{ and }
		\mathbf e_{\bar *i}=(e_1\mathbin{\bar *}e_i,\ldots,
		e_{i-1}\mathbin{\bar *}e_i,e_{i+1},\ldots,e_{n+1}).$ The faces $\mathbf x_{*i}$ and $\mathbf x_{\widehat i}$ become
	$\mathbf e_{\widehat i}$ and $\mathbf e_{\bar *i}$, respectively.
	Thus \eqref{eq:higher-beck-differential} becomes
	$\delta_Q^n=(-1)^n d^n$, where
	\begin{equation}\label{eq:beck-split-differential}
		\begin{aligned}
			(d^nF)(\mathbf e)
			={}\sum_{i=2}^{n+1}(-1)^i
			\left(
			F(\mathbf e_{\widehat i})
			-\alpha_{e_1\mathbin{\bar *}e_i,e_i}
			F(\mathbf e_{\bar *i})
			\right)
			-\beta_{e_1\mathbin{\bar *}e_2,e_2}
			F(e_2,\ldots,e_{n+1}).
		\end{aligned}
	\end{equation}
	
	Define the dual Litherland--Nelson operator
	\cite[Lemma~2.1 and Theorem~2.1]{MR1952425} by
	\begin{equation}\label{eq:beck-split-retraction}
			(\vartheta^nF)(\mathbf e)
			=\sum_{\epsilon\in\{0,1\}^{n-1}}(-1)^{|\epsilon|}
			F(e_1,e_2^{(\epsilon_2)},\ldots,e_n^{(\epsilon_n)}),
	\end{equation}
	where 	$e_i^{(0)}=e_i,~ e_i^{(1)}=e_{i-1},~ \vartheta^1=\id.$ The replacements use the original entries of $\mathbf e$.
	All summands lie in $A_{e_1}$.
	If $e_i=e_{i+1}$, terms with opposite values of
	$\epsilon_{i+1}$ cancel.
	If $F$ is normalized, the first replacement in each nonidentity
	summand creates adjacent equal entries.
	Hence $\vartheta^nF$ is normalized and $\vartheta^nF=F$
	for normalized $F$.
	
	For $F\in\widetilde C^n$, $n\geq2$, define
	$$
	\begin{aligned}
		F_z(\mathbf v)&=F(\mathbf v,z),\\
		(T_zF)(\mathbf e)
		&=\alpha_{e_1\mathbin{\bar *}z,z}
		F(e_1\mathbin{\bar *}z,\ldots,e_n\mathbin{\bar *}z),\\
		h_F(\mathbf v)
		&=\bigl(\vartheta^{n-1}F_{v_{n-1}}\bigr)(\mathbf v),
		\qquad \mathbf v\in X^{n-1}.
	\end{aligned}
$$	
	Equations \eqref{eq:beck-split-differential} and
	\eqref{eq:beck-split-retraction} give
	\begin{equation}\label{eq:beck-split-slices}
		\begin{aligned}
			\vartheta^nT_z&=T_z\vartheta^n,\\
			(\vartheta^nF)_z&=\vartheta^{n-1}F_z-h_F,\\
			(d^nF)_z&=d^{n-1}F_z+(-1)^{n+1}(F-T_zF).
		\end{aligned}
	\end{equation}
	
	By \eqref{eq:module4}, $(d^1F)(e,e)	=(\id-\alpha_{e,e}-\beta_{e,e})F(e)=0,$
	so $d^1\vartheta^1=\vartheta^2d^1$.
	Assume
	$d^{n-1}\vartheta^{n-1}=\vartheta^nd^{n-1}$.
	Fix $\mathbf e=(e_1,\ldots,e_n)$ and put $c=e_n$;
	the parameter $c$ is held fixed when operators act on $F_c$.
	Expanding \eqref{eq:beck-split-differential}, every face except
	the last retains $c$, including the $\beta$-face, and therefore
	cancels.
	Since $c\mathbin{\bar *}c=c$, the remaining terms are
	\begin{equation}\label{eq:beck-split-last-face}
		\begin{aligned}
			(d^{n-1}h_F)(\mathbf e)
			-\bigl(\vartheta^nd^{n-1}F_c\bigr)(\mathbf e)
			&=	\bigl[d^{n-1}(h_F-\vartheta^{n-1}F_c)\bigr](\mathbf e)\\
			&=(-1)^n\Bigl[	-(\vartheta^nF)(\mathbf e)+\alpha_{e_1\mathbin{\bar *}c,c}(\vartheta^nF)(e_1\mathbin{\bar *}c,\ldots,e_n\mathbin{\bar *}c)\Bigr]\\
			&=(-1)^{n+1}
			(\vartheta^nF-T_c\vartheta^nF)(\mathbf e).
		\end{aligned}
	\end{equation}
	Using \eqref{eq:beck-split-slices} and
	\eqref{eq:beck-split-last-face}, we obtain
	$$
		(d^n\vartheta^nF-\vartheta^{n+1}d^nF)(\mathbf e,z)=-(d^{n-1}h_F)(\mathbf e)
		+\bigl(\vartheta^nd^{n-1}F_c\bigr)(\mathbf e)+(-1)^{n+1}
		(\vartheta^nF-T_c\vartheta^nF)(\mathbf e)=0.
	$$
	Thus $\vartheta^\bullet$ commutes with $d$ and hence with
	$\delta_Q$.
	Returning to the original coordinates gives
	$\vartheta_{\mathcal A}^\bullet$, naturally in $\mathcal A$.
	The inverse cochain isomorphisms
	\[
	F\longmapsto(\vartheta_{\mathcal A}F,[F]),
	\qquad
	(Q,[F])\longmapsto Q+F-\vartheta_{\mathcal A}F
	\]
	give
	$C_{R,+}^\bullet\cong
	C_{Q,+}^\bullet\oplus C_{D,+}^\bullet$;
	the second map is well defined because
	$\vartheta_{\mathcal A}$ is the identity on
	$C_{Q,+}^\bullet$.
	Taking cohomology proves the assertion.
\end{proof}

\begin{remark}
	\label{rem:normalization-versus-truncation}
	The splitting identifies quandle cohomology with a direct summand of
	rack cohomology; the degenerate summand need not vanish.
	Positive-degree truncation is a separate convention, already specified
	in \eqref{eq:positive-quandle-cohomology}.
\end{remark}

      \medskip
        \section{Degree-two comparisons for group-derived quandles}\label{Degree-two comparisons}
      \subsection{The core quandle}\label{sec:core}
    Fix a left $G$-module $A$ and for $x,y\in G$ put $t=yx^{-1}$. Define a homogeneous family $\cC_{G,A}$ over $\Core(G)$ by $  (\cC_{G,A})_x=A$ and
    \begin{equation}\label{eq:core-module}
    \alpha^{\mathrm C}_{x,y}(a)=-t\cdot a,
    \qquad \beta^{\mathrm C}_{x,y}(b)=b+t\cdot b.
    \end{equation}
    For a normalized group cocycle $c$, define
    \begin{equation}\label{eq:core-cocycle}
    \lambda_c(x,y)=c(t,y)-c(t,x).
    \end{equation}

    \begin{theorem}\label{thm:core}
    For every group $G$ and every left $G$-module $A$,
    \eqref{eq:core-module} defines a homogeneous Beck module
    $\cC_{G,A}$ over $\Core(G)$. Formula~\eqref{eq:core-cocycle} induces
    a natural homomorphism
    \begin{equation}\label{eq:core-map}
      \Lambda_{G,A}:\Hgp(G;A)\longrightarrow
      H_Q^2(\Core(G);\cC_{G,A}),\qquad[c]\longmapsto[\lambda_c].
    \end{equation}
    The  extension $E(\cC_{G,A},\lambda_c)$ is identified with
    $\Core(E_c)$ over $\Core(G)$ by the identity on $A\times G$. Its
    operation is
    \begin{equation}\label{eq:core-extension-operation}
      (a,x)*_{\mathrm C}(b,y)=
      \bigl(-t\cdot a+b+t\cdot b+\lambda_c(x,y),yx^{-1}y\bigr).
    \end{equation}
    \end{theorem}
    \begin{proof}
    Since $tx=y$, the equation \eqref{eq:factor-set} gives
    $s(y)s(x)^{-1}=\iota(-c(t,x))s(t).$
    Multiplication by $s(y)$ gives
    \begin{equation}\label{eq:core-section}
      s(y)s(x)^{-1}s(y)=\iota(\lambda_c(x,y))s(ty).
    \end{equation}
    For $u=\iota(a)s(x)$ and $v=\iota(b)s(y)$, the defining action of
    $G$ on $A$ gives
    $$
    vu^{-1}v
    =\iota\bigl(b+t\cdot(-a+b)\bigr)s(y)s(x)^{-1}s(y).
    $$
    Together with \eqref{eq:core-section}, this is
    \eqref{eq:core-extension-operation}.

    For $c=0$, the constant term is $\lambda_0=0$, and the operation
    above is the core operation of $A\rtimes G$. Since
    $\alpha^{\mathrm C}_{x,y}=-yx^{-1}\cdot(-)$ is invertible, Lemma
    \ref{lem:affine} gives the Beck-module identities. Applying the
    same lemma to $\Core(E_c)$ gives
    $\lambda_c\in Z_Q^2(\Core(G);\mathcal C_{G,A})$ for arbitrary $c$.
    In particular, $\lambda_c(x,x)=c(1,x)-c(1,x)=0$.

    If $c'=c+\delta_Gv$, then $tx=y$ and
    \begin{align*}
      \lambda_{c'}(x,y)-\lambda_c(x,y)
      =(\delta_Gv)(t,y)-(\delta_Gv)(t,x)
     =-t\cdot v(x)+v(y)+t\cdot v(y)-v(ty)
    =(\delta_Qv)(x,y).
    \end{align*}
    Thus \eqref{eq:core-map} is well defined. Additivity follows from
    \eqref{eq:core-cocycle}.
    \end{proof}

    \begin{corollary}\label{cor:core-symmetric}
    If $G$ is abelian and $A$ has trivial $G$-action, restriction along
    \eqref{eq:ext1-symmetric} gives
    $$  \Ext^1_{\Z}(G,A)\longrightarrow H_Q^2(\Core(G);\cC_{G,A}).$$
    This is the core comparison of \cite[Theorem~10.2]{MR4282648}, with
    $\alpha^{\mathrm C}=-\id_A$ and $\beta^{\mathrm C}=2\id_A$.
    \end{corollary}

  \begin{proof}
    The trivial $G$-action gives
    $\alpha^{\mathrm C}_{x,y}=-\id_A$ and
    $\beta^{\mathrm C}_{x,y}=2\id_A$.
    By \eqref{eq:ext1-symmetric}, symmetric cocycles represent precisely
    the extensions with abelian middle group. Restricting the core
    extension construction to these classes gives the factor set
    \eqref{eq:core-cocycle}, which is the additive form of
    \cite[Theorem~10.2]{MR4282648}.
  \end{proof}

    \begin{remark}
    The module in this specialization is not, in general, the trivial
    quandle module: that module has $\alpha=\id$ and $\beta=0$.
    Theorem~\ref{thm:core} applies to all extension classes, not just
    those in the symmetric subgroup.
    \end{remark}

    \begin{example}
      Let $G=C_2=\{1,s\}$ and let $A=\mathbb Z/4$ with the
      nontrivial $G$-action $ s\cdot a=-a.$
      Define a normalized group $2$-cochain by
      $$
      c(s,s)=2,
      \qquad
      c(1,1)=c(1,s)=c(s,1)=0.
      $$
      The cocycle identity holds: the only case with all three
      arguments nonidentity reduces to $2=-2$ in $\mathbb Z/4$.
      Moreover, for every normalized $1$-cochain $v$, $(\delta_Gv)(s,s)=v(s)+s\cdot v(s)-v(1)=0.$
      Hence $[c]\neq0$ in $H_{\mathrm{gp}}^2(G;A)$.

      The quandle $\operatorname{Core}(C_2)$ is trivial:
      $x*y=x$. Its induced Beck module has structure maps
      $$
      (\alpha_{x,y},\beta_{x,y})  = \begin{cases}
        (-\operatorname{id}_A,\,2\operatorname{id}_A),
        & x=y,\\
        (\operatorname{id}_A,\,0),
        & x\neq y.
      \end{cases}
      $$
      The comparison cocycle satisfies
      $ \lambda_c(1,s)=\lambda_c(s,1)=2,
      \text{ and }
      \lambda_c(1,1)=\lambda_c(s,s)=0. $
      Every quandle $2$-coboundary for this Beck module is zero.
      Therefore,
      $[\lambda_c]\neq0 \in H_Q^2\bigl(\operatorname{Core}(C_2);\mathcal C_{G,A}\bigr).$
      Thus the core comparison has nonzero image even when the
      prescribed group action on the coefficients is nontrivial.
    \end{example}

    \medskip
      \subsection{Power-conjugation quandles}
      \label{sec:conj}
      Let $A$ be a left $G$-module. For $n\in\Z$
      put
      \begin{equation}\label{eq:norm}
        \nu_n(y)=
        \begin{cases}
          \displaystyle\sum_{j=0}^{n-1}y^j,&n>0,\\
          0,&n=0,\\
          \displaystyle-\sum_{j=n}^{-1}y^j,&n<0.
        \end{cases}
      \end{equation}
      Thus $(y-1)\nu_n(y)=y^n-1$. For a normalized group cocycle $c$, define
      \begin{equation}\label{eq:power-defect}
        \pi_n^c(y)=
        \begin{cases}
          \displaystyle\sum_{j=0}^{n-1}c(y^j,y),&n>0,\\
          0,&n=0,\\
          \displaystyle-\sum_{j=n}^{-1}c(y^j,y),&n<0.
        \end{cases}
      \end{equation}
    For fixed $n$ and $y$, $\pi_n^c(y)$ is linear in $c$.  The definitions give,
      for every $m\in\Z$,
      \begin{align}
        \nu_{m+1}(y)&=\nu_m(y)+y^m,
        \label{eq:norm-recurrence}\\
        \pi_{m+1}^c(y)&=\pi_m^c(y)+c(y^m,y),
        \qquad \pi_0^c(y)=0.
        \label{eq:power-recurrence}
      \end{align}

      Write $(b,y)^m=(a_m,y^m)$. The crossed-product multiplication gives
      $$
      a_0=0,\qquad
      a_{m+1}=a_m+y^m\cdot b+c(y^m,y)\quad(m\in\mathbb Z).
      $$
      The sequence $\nu_m(y)\cdot b+\pi_m^c(y)$ has the same initial value and satisfies the same recurrence. The recurrence determines all terms with positive index, and its rearrangement
      $a_m=a_{m+1}-y^m\cdot b-c(y^m,y)$ determines all terms with
      negative index. Hence
      \begin{equation}\label{eq:power-coordinate}
        (b,y)^n=\bigl(\nu_n(y)\cdot b+\pi_n^c(y),y^n\bigr)
        \qquad(n\in\mathbb Z).
      \end{equation}
      Taking $b=0$ gives $s(y)^n=\iota(\pi_n^c(y))s(y^n)$. Define
      \begin{equation}\label{eq:n-conj-module}
        \alpha^{(n)}_{x,y}(a)=y^{-n}\cdot a,\qquad
        \beta^{(n)}_{x,y}(b)=\bigl(y^{-n}(x-1)\nu_n(y)\bigr)\cdot b.
      \end{equation}
      The corresponding cocycle is
      \begin{equation}\label{eq:n-conj-cocycle}
        \gamma_c^{(n)}(x,y)
        =y^{-n}\cdot\bigl((x-1)\cdot \pi_n^c(y)+c(x,y^n)-c(y^n,y^{-n}xy^n)\bigr)
      \end{equation}
      for all $x,y \in G$.

      \begin{theorem}\label{thm:n-conj}
        Let $n\in\Z$, let $G$ be a group, and let $A$ be a left
        $G$-module. Then \eqref{eq:n-conj-module} defines a homogeneous
        Beck module $\cJ^{(n)}_{G,A}$ over $\Conj_n(G)$.

        For every normalized group $2$-cocycle
        $c\colon G\times G\to A$, the map $\gamma_c^{(n)}$ defined in
        \eqref{eq:n-conj-cocycle} is a quandle $2$-cocycle with coefficients
        in $\cJ^{(n)}_{G,A}$. Moreover, the assignment  $ [c]\longmapsto[\gamma_c^{(n)}]$ induces a natural homomorphism
        \begin{equation}\label{eq:n-conj-map}
          \Gamma^{(n)}_{G,A}\colon
          H^2_{\mathrm{gp}}(G;A)
          \longrightarrow
          H_Q^2\bigl(\Conj_n(G);\cJ^{(n)}_{G,A}\bigr).
        \end{equation}
      \end{theorem}

      \begin{proof}
        Let $c$ be a normalized group $2$-cocycle. Write
        $(b,y)^{-n}(a,x)(b,y)^n=(a',y^{-n}xy^n).$
        Multiplying by $(b,y)^n$ on the left and using
        \eqref{eq:power-coordinate} gives
        \begin{align*}
          \nu_n(y)\cdot b+\pi_n^c(y)+y^n\cdot a'
          +c(y^n,y^{-n}xy^n) =a+x\cdot\bigl(\nu_n(y)\cdot b+\pi_n^c(y)\bigr)
          +c(x,y^n).
        \end{align*}
        Solving for $a'$ yields
        $$
        a'=\alpha^{(n)}_{x,y}(a)+\beta^{(n)}_{x,y}(b)+\gamma_c^{(n)}(x,y).
        $$
        Thus these formulas give the operation of $\Conj_n(E_c)$.
        For $c=0$, one has $\pi_n^0=0$ and $\gamma_0^{(n)}=0$.
        Since $\alpha^{(n)}_{x,y}=y^{-n}\cdot(-)$ is invertible, Lemma
        \ref{lem:affine} applied to $\Conj_n(A\rtimes G)$ proves the
        Beck-module identities. Applying it to $\Conj_n(E_c)$ then gives
        the cocycle identity and diagonal normalization for
        $\gamma_c^{(n)}$.

        Let $c'=c+\delta_Gv$, where $v(1)=0$. For every $m\in\mathbb Z$,
        \begin{align*}
          \bigl(\nu_{m+1}(y)\cdot v(y)-v(y^{m+1})\bigr) -\bigl(\nu_m(y)\cdot v(y)-v(y^m)\bigr) =(\delta_Gv)(y^m,y).
        \end{align*}
        Together with the recurrence for $\pi_m^c$ and the value at $m=0$,
        this gives
        \begin{equation}\label{eq:power-section-change}
          \pi_n^{c'}(y)-\pi_n^c(y)=\nu_n(y)\cdot v(y)-v(y^n)
          ~, \text{ for } n\in\mathbb Z.
        \end{equation}
        Substituting into \eqref{eq:n-conj-cocycle}, and using
        $y^n(y^{-n}xy^n)=xy^n$, yields
        \begin{align*}
          \gamma_{c'}^{(n)}(x,y)-\gamma_c^{(n)}(x,y)
          =y^{-n}\cdot v(x)
          +\bigl(y^{-n}(x-1)\nu_n(y)\bigr)\cdot v(y)
          -v(y^{-n}xy^n)
          =(\delta_Qv)(x,y).
        \end{align*}
        The assignment therefore descends to cohomology. It is additive
        because $\pi_n^c$ and $\gamma_c^{(n)}$ are linear in $c$.
        Naturality is established in Lemma \ref{lem:comparison-naturality}.
      \end{proof}

      \begin{proposition}
        \label{prop:n-conj-realization}
        Let $c\colon G\times G\to A$ be a normalized group $2$-cocycle,
        and let $E_c=A\times_cG$. Then the quandle extension $  E\bigl(\cJ^{(n)}_{G,A},\gamma_c^{(n)}\bigr)
        \longrightarrow \Conj_n(G)$ is isomorphic to $  \Conj_n(E_c)\longrightarrow\Conj_n(G).$
        Under the identification of both underlying sets with $A\times G$,
        this isomorphism is the identity map. Their common operation is
        \begin{equation}\label{eq:n-conj-operation}
          (a,x)*_n(b,y)
          =
          \bigl(
          \alpha^{(n)}_{x,y}(a)
          +\beta^{(n)}_{x,y}(b)
          +\gamma_c^{(n)}(x,y),
          y^{-n}xy^n
          \bigr).
        \end{equation}
      \end{proposition}

    \begin{proof}
      The coordinate calculation in the proof of Theorem
      \ref{thm:n-conj} identifies the two operations on
      $A\times G$ and preserves the projection to $G$.
    \end{proof}

    \begin{corollary}\label{cor:conj-specialization}
      For $n=1$, write $\cJ_{G,A}=\cJ^{(1)}_{G,A}$ and
      $\Gamma_{G,A}=\Gamma^{(1)}_{G,A}$. The module has structure maps
      \begin{equation}\label{eq:conj-module}
        \alpha^{\mathrm J}_{x,y}(a)=y^{-1}\cdot a,
        \qquad
        \beta^{\mathrm J}_{x,y}(b)=y^{-1}\cdot(x\cdot b-b),
      \end{equation}
      and the natural homomorphism
      $\Gamma_{G,A}\colon H^2_{\mathrm{gp}}(G;A)
      \longrightarrow H_Q^2(\Conj(G);\cJ_{G,A})$
      is given by $[c]\mapsto[\gamma_c]$, where
      \begin{equation}\label{eq:conj-cocycle}
        \gamma_c(x,y)=y^{-1}\cdot\bigl(c(x,y)-c(y,y^{-1}xy)\bigr).
      \end{equation}
      The extension represented by $\gamma_c$ is identified with
      $\Conj(E_c)\to\Conj(G)$ by the identity on $A\times G$.
    \end{corollary}
    \begin{proof}
      Set $n=1$ in the preceding theorem and proposition, using
      $\nu_1(y)=1$ and $\pi_1^c(y)=0$.
    \end{proof}

      \begin{remark}
        For trivial $G$-action, the coefficient module is trivial and
        \eqref{eq:conj-cocycle} becomes $c(x,y)-c(y,y^{-1}xy)$. This recovers
        \cite[Theorem~7.1]{MR1990571} and \cite[Theorem~10.3]{MR4282648}.
      \end{remark}

      \begin{example}
        \label{ex:power-parameter}
        Let $p$ be a prime, let $G=\mathbb F_p^2$ be additive, and let
        $A=\mathbb F_p$ have trivial $G$-action. The bilinear map $c(x,y)=x_1y_2$
        is a normalized group $2$-cocycle. For every $n\in\mathbb Z$,
        \begin{equation}\label{eq:power-parameter-example}
          \gamma_c^{(n)}(x,y)=n(x_1y_2-y_1x_2).
        \end{equation}
        Indeed, the term involving $\pi_n^c$ vanishes because the action
        is trivial, while bilinearity gives
        $c(x,ny)-c(ny,x)=n(c(x,y)-c(y,x))$.
        Since $G$ is abelian, $\Conj_n(G)$ is a trivial quandle, and the
        induced Beck module has $\alpha=\id_A$ and $\beta=0$.
        All quandle $2$-coboundaries therefore vanish. Evaluation of
        \eqref{eq:power-parameter-example} at $(e_1,e_2)$ gives $n$
        modulo $p$, so the class is nonzero precisely when $p\nmid n$.
      \end{example}

      \begin{corollary}\label{thm:maximal}
        Let $w(x,y)$ be a fixed group word defining a quandle $Q_w(G)$ on
        every group $G$. For every left $G$-module $A$, the corresponding
        construction gives a homogeneous Beck module $\cA^w_{G,A}$ and a
        natural homomorphism
        $$
        \Psi^w_{G,A}:\Hgp(G;A)\longrightarrow
        H_Q^2(Q_w(G);\cA^w_{G,A})
        $$
        whose extension is $Q_w(E_c)\to Q_w(G)$.
      \end{corollary}
    \begin{proof}
      By \eqref{eq:word-classification}, the core and power-conjugation
comparisons cover every possible word. Apply Theorems~\ref{thm:core}
and \ref{thm:n-conj}.
    \end{proof}

    \begin{lemma}\label{lem:comparison-naturality}
      Let $f\colon H\to G$ be a group homomorphism, let $A$ be a left
      $G$-module, and let $B$ be a left $H$-module. Suppose that
      $\ell\colon A\to B$ is an additive map satisfying
      \begin{equation}\label{eq:naturality-compatible-coefficients}
        \ell\bigl(f(h)\cdot a\bigr)=h\cdot\ell(a)
        \qquad(h\in H,\ a\in A).
      \end{equation}
      Equivalently, $\ell\colon f^*A\to B$ is $H$-linear.
      For a cochain $F$ of degree $r$, define
      $$
      \bigl((f,\ell)^*F\bigr)(h_1,\ldots,h_r)
      =\ell\bigl(F(f(h_1),\ldots,f(h_r))\bigr).
      $$
      This rule defines cochain maps for group cohomology and for the
      core and power-conjugation quandle complexes with their induced
      Beck modules. Write $(f,\ell)^*_{\mathrm{gp}}$, $(f,\ell)^*_{\mathrm C}$,
      and $(f,\ell)^*_n$ for the resulting maps on cohomology, respectively.
      Then, for every $n\in\mathbb Z$,
      \begin{align}
        (f,\ell)^*_{\mathrm C}\circ\Lambda_{G,A}
        &=\Lambda_{H,B}\circ(f,\ell)^*_{\mathrm{gp}},
        \label{eq:core-naturality}\\
        (f,\ell)^*_n\circ\Gamma^{(n)}_{G,A}
        &=\Gamma^{(n)}_{H,B}\circ(f,\ell)^*_{\mathrm{gp}}.
        \label{eq:power-conjugation-naturality}
      \end{align}
      Thus the comparisons are contravariant in the group and covariant
      in the coefficient module, with coefficient changes understood
      through \eqref{eq:naturality-compatible-coefficients}.
    \end{lemma}

    \begin{proof}
      Let $f_{\#}\colon\mathbb Z[H]\to\mathbb Z[G]$ be the induced
      homomorphism of group rings. Equation
      \eqref{eq:naturality-compatible-coefficients} implies
      $$
      \ell\bigl(f_{\#}(\xi)\cdot a\bigr)=\xi\cdot\ell(a)
      \text{ for } \xi\in\mathbb Z[H],\ a\in A.
      $$
      Every coefficient operator in the core and power-conjugation
      modules is the action of a group-ring element. Since $f$ preserves
      products and inverses, the preceding identity shows that $\ell$
      intertwines the corresponding $\alpha$- and $\beta$-maps. Moreover,
      $f$ induces quandle homomorphisms
      $\operatorname{Core}(H)\to\operatorname{Core}(G)$ and
      $\operatorname{Conj}_n(H)\to\operatorname{Conj}_n(G)$.
      Consequently $(f,\ell)^*$ commutes with the quandle differential.
      The same compatibility with the group action shows that it
      commutes with the group differential. It also preserves
      normalization in both complexes.

      Let $c$ be a normalized group $2$-cocycle and put
      $c^{f,\ell}=(f,\ell)^*c$. The defining signed sums give
      $$
      f_{\#}(\nu_n(y))=\nu_n(f(y)),
      \qquad
      \pi_n^{c^{f,\ell}}(y)=\ell\bigl(\pi_n^c(f(y))\bigr),
      ~ \text{ for } n\in\mathbb Z,\ y\in H.
      $$
      Substituting these identities into the formulas for the comparison
      cocycles gives, for all $x,y\in H$,
      \begin{align*}
        \lambda_{c^{f,\ell}}(x,y)
        &=\ell\bigl(\lambda_c(f(x),f(y))\bigr),\\
        \gamma_{c^{f,\ell}}^{(n)}(x,y)
        &=\ell\bigl(\gamma_c^{(n)}(f(x),f(y))\bigr).
      \end{align*}
      Passing to cohomology proves the asserted identities.
    \end{proof}

  \medskip
        \section{An explicit all-degree conjugation comparison}
      \label{all-degree conjugation comparison}
      Let $G$ be a group and let $A$ be a left $G$-module. Equip
      $\operatorname{Conj}(G)$ with the Beck module $\cJ_{G,A}$
      of  Corollary \ref{cor:conj-specialization}, and write $x^g=g^{-1}xg$.

     For $m\geq1$ and $\sigma\in S_m$, define
      $y_{\sigma,j}\in G$ as follows. Form the set $  I_{\sigma,j}=\{\sigma(i):1\leq i<j,\ \sigma(i)>\sigma(j)\}.$
      If $I_{\sigma,j}=\{r_1<\cdots<r_s\}$, put
      \begin{equation}\label{eq:conj-permutation-entries}
        y_{\sigma,j}=x_{\sigma(j)}^{x_{r_1}\cdots x_{r_s}}.
      \end{equation}
      The product is $1$ when the set is empty. The increasing order
      $r_1<\cdots<r_s$ is essential when $G$ is nonabelian.

      For a normalized group cochain $f\in C^m_{\mathrm{gp}}(G;A)$, define
      \begin{equation}\label{eq:conj-higher-cochain-map}
\begin{aligned}
  (\mathcal T_mf)(x_1,\ldots,x_m)
  ={}(-1)^{\binom{m-1}{2}}(x_2\cdots x_m)^{-1}\cdot\sum_{\sigma\in S_m}\operatorname{sgn}(\sigma)
    f(y_{\sigma,1},\ldots,y_{\sigma,m}).
\end{aligned}
\end{equation}
      We recall the relevant signed-permutation calculation underlying
      Kabaya's chain map \cite[\S8D]{MR2988494}.
      Let $B_\bullet(G)$ denote the normalized left
      $\mathbb Z[G]$-free bar complex, with degree-$m$ term
      $$
      B_m(G)=\mathbb Z[G]\otimes_{\mathbb Z}
      \mathbb Z[(G\setminus\{1_G\})^m] \qquad
      \text{ for } m\geq1,
      $$
      and $B_0(G)=\mathbb Z[G]$.
      A bar symbol containing an identity entry is interpreted
      as zero. Its boundary is
      \begin{equation}\label{eq:conj-bar-boundary}
\begin{aligned}
  \partial_B[g_1|\cdots|g_m]
  ={}g_1[g_2|\cdots|g_m]+\sum_{j=1}^{m-1}(-1)^j
    [g_1|\cdots|g_jg_{j+1}|\cdots|g_m]
    +(-1)^m[g_1|\cdots|g_{m-1}].
\end{aligned}
\end{equation}
      There are natural identifications
      \begin{equation}\label{eq:bar-cochain-identification}
        C_{\mathrm{gp}}^m(G;A)
        \cong
        \operatorname{Hom}_{\mathbb Z[G]}(B_m(G),A),
      \end{equation}
      under which
      $\delta_G^m f=f\circ\partial_{B,m+1}$.
      Thus the bar boundary is dual to
      \eqref{eq:group-differential}.   Define
      $$
      \Psi_m(\mathbf x)=\sum_{\sigma\in S_m}\operatorname{sgn}(\sigma)
      [y_{\sigma,1}|\cdots|y_{\sigma,m}].
      $$

      \begin{lemma}
        \label{lem:conj-permutation-chain}
        For every $m\geq2$,
        \begin{equation}\label{eq:conj-permutation-boundary}
\begin{aligned}
  \partial_B\Psi_m(\mathbf x)
  ={}(x_1-1)\Psi_{m-1}(x_2,\ldots,x_m)+\sum_{i=2}^{m}(-1)^i
    \bigl(\Psi_{m-1}(\mathbf x_{\widehat i})-x_i\Psi_{m-1}(\mathbf x_{*i})\bigr).
\end{aligned}
\end{equation}
        Moreover, $\Psi_m(\mathbf x)=0$ if
        $x_i=x_{i+1}$ for some $i$.
      \end{lemma}

      \begin{proof}
        For a subset $S\subseteq\{1,\ldots,m\}$ and $i\notin S$,
        define
        \[
        L_i(S)=x_i^{\prod_{j\in S,\,j>i}^{\nearrow}x_j},
        \]
        where the arrow indicates multiplication in increasing order of
        indices. The entries associated with $\sigma$ are
        $y_{\sigma,j}=L_{\sigma(j)}(\{\sigma(1),\ldots,\sigma(j-1)\})$.
        For $i<j$ outside $S$, the ordered-product definition gives
        \[
        L_j(S\cup\{i\})=L_j(S),\qquad
        L_i(S\cup\{j\})=L_i(S)*L_j(S).
        \]
        Thus interchanging two adjacent entries $i,j$ replaces their
        labels $(a,b)$ by $(b,a*b)$, where $a=L_i(S)$ and $b=L_j(S)$.
        The merged bar entry is unchanged, since $ab=b(a*b)$, and the
        other bar entries are unchanged. The permutation sign is
        reversed, so all internal bar faces cancel in pairs.

      For the first bar face, fix $\sigma(1)=i$. Its first label is
      $x_i$. Removing this entry leaves the labels defining
      $\Psi_{m-1}(\mathbf x_{*i})$: the coordinates with index less
      than $i$ are conjugated by $x_i$, while the later coordinates
      are unchanged. Moving $i$ to the first position contributes the sign $(-1)^{i-1}$.
        Thus the sum of the first faces is
        \[
        \sum_{i=1}^m(-1)^{i-1}x_i\Psi_{m-1}(\mathbf x_{*i}),
        \]
        where $\mathbf x_{*1}=(x_2,\ldots,x_m)$.

        In the last bar face, group permutations by their last value
        $\sigma(m)=i$. The preceding edge labels are those for
        $\mathbf x_{\widehat i}$. Moving $i$ to the last position
        contributes $(-1)^{m-i}$, and the last bar-face sign is $(-1)^m$.
        Consequently the sum of the last faces is
        \[
        \sum_{i=1}^m(-1)^i\Psi_{m-1}(\mathbf x_{\widehat i}).
        \]
        Combining the first and last faces, and separating $i=1$, gives
        \eqref{eq:conj-permutation-boundary}.

        Finally, if $x_i=x_{i+1}$, interchange the values $i$ and $i+1$
        in each permutation. This is a sign-reversing involution on $S_m$.
        The corresponding bar entries agree: there is no original index
        strictly between $i$ and $i+1$, and conjugation by an element itself
        fixes that element. Thus the summands cancel in pairs, giving
        $\Psi_m(\mathbf x)=0$.
      \end{proof}

      \begin{theorem}
        \label{thm:conj-higher-comparison}
        Let $G$ be a group and $A$ a left $G$-module. The maps
        \eqref{eq:conj-higher-cochain-map} satisfy
        \begin{equation}\label{eq:conj-higher-cochain-identity}
          \delta_Q^m\mathcal T_m
          =\mathcal T_{m+1}\delta_G^m
          \qquad(m\geq1).
        \end{equation}
        For every $m\geq2$, they therefore induce natural homomorphisms
        \begin{equation}\label{eq:conj-higher-map}
          \mathcal T^m_{G,A}\colon
          H^m_{\mathrm{gp}}(G;A)
          \longrightarrow H_Q^m(\Conj(G);\cJ_{G,A}).
        \end{equation}
        In degree two this is the conjugation-extension comparison:
        $\mathcal T^2_{G,A}=\Gamma_{G,A}$.
      \end{theorem}

      \begin{proof}
        For $m\geq1$ put
        \[
        p_m=x_2\cdots x_m,\qquad
        s_m=(-1)^{\binom{m-1}{2}},\qquad
        \Phi_m(\mathbf x)=s_mp_m^{-1}\Psi_m(\mathbf x)
        \in B_m(G).
        \]
        If $f$ is viewed as a $\mathbb Z[G]$-linear map $B_m(G)\to A$,
        then $\mathcal T_mf(\mathbf x)=f(\Phi_m(\mathbf x))$.
      We compute $\partial_B\Phi_{m+1}$ and compare its coefficients
      with the differential \eqref{eq:higher-beck-differential}.

        Fix $\mathbf x=(x_1,\ldots,x_{m+1})$, and set
        $p=x_2\cdots x_{m+1}$. For $2\leq i\leq m+1$ let
        $R_i=x_{i+1}\cdots x_{m+1}$. Then $E_i=R_i^{-1}x_iR_i.$
        Write $p_{\widehat i}$ and $p_{*i}$ for the products of the
        entries after the first in $\mathbf x_{\widehat i}$ and
        $\mathbf x_{*i}$, respectively. A direct calculation gives
        \begin{equation}\label{eq:conj-higher-transport-identities}
          p^{-1}p_{\widehat i}=E_i^{-1},
          \qquad
          p^{-1}x_ip_{*i}=1.
        \end{equation}
        Indeed, $p_{*i}=x_i^{-1}(x_2\cdots x_{i-1})x_iR_i,$
        so that $x_ip_{*i}=p$. Furthermore, putting
        $R=x_3\cdots x_{m+1}$, we have $D_2=R^{-1}x_1R, \text{ and } E_2=R^{-1}x_2R.$
        Consequently the corresponding group-ring identity is
        \begin{equation}\label{eq:conj-higher-beta-identity}
          p^{-1}(x_1-1)R
          =E_2^{-1}(D_2-1).
        \end{equation}

        Since $s_{m+1}=(-1)^{m-1}s_m$, Lemma
        \ref{lem:conj-permutation-chain} and
        \eqref{eq:conj-higher-transport-identities}--\eqref{eq:conj-higher-beta-identity} give
        \begin{align*}
  \partial_B\Phi_{m+1}(\mathbf x)
  ={}&s_{m+1}p^{-1}\Bigg\{(x_1-1)\Psi_m(x_2,\ldots,x_{m+1})+\sum_{i=2}^{m+1}(-1)^i
    \bigl(\Psi_m(\mathbf x_{\widehat i})
    -x_i\Psi_m(\mathbf x_{*i})\bigr)\Bigg\}\\
  ={}&(-1)^m\Bigg\{\sum_{i=2}^{m+1}(-1)^i
    \bigl(\Phi_m(\mathbf x_{*i})
    -E_i^{-1}\Phi_m(\mathbf x_{\widehat i})\bigr)-E_2^{-1}(D_2-1)
    \Phi_m(x_2,\ldots,x_{m+1})\Bigg\}.
\end{align*}
        Here $E_i^{-1}$ and $E_2^{-1}(D_2-1)$ act on the bar
        chains by left multiplication in $\mathbb Z[G]$.

        Apply the $\mathbb Z[G]$-linear map $f\colon B_m(G)\to A$.
        The resulting expressions are precisely
        $\alpha_{D_i,E_i}=E_i^{-1}\cdot-$ and
        $\beta_{D_2,E_2}=E_2^{-1}(D_2-1)\cdot-$.
        Thus \eqref{eq:higher-beck-differential} yields
        $$
        f(\partial_B\Phi_{m+1}(\mathbf x))  =(\delta_Q^m\mathcal T_mf)(\mathbf x).
        $$
        On the other hand, the normalized group coboundary is dual to
        the bar differential, so
        $$
        f(\partial_B\Phi_{m+1}(\mathbf x)) =(\mathcal T_{m+1}\delta_G^mf)(\mathbf x).
        $$
        This proves \eqref{eq:conj-higher-cochain-identity}.

        By Lemma \ref{lem:conj-permutation-chain}, $\Phi_m$ vanishes on
        quandle-degenerate tuples. Hence $\mathcal T_m$ takes normalized
        group cochains to normalized quandle cochains. For $m\geq2$,
        \eqref{eq:conj-higher-cochain-identity} shows that group cocycles
        map to quandle cocycles and group coboundaries to quandle
        coboundaries. Thus \eqref{eq:conj-higher-map} is well defined.

      For $f$ and $\ell$ as in Lemma \ref{lem:comparison-naturality}, the
      homomorphism $f$ preserves the conjugating products defining
      $y_{\sigma,j}$. Therefore the defining formula for $\mathcal T_m$
      gives
      $$
      (f,\ell)^*_{Q}\,\mathcal T_m^{G,A}  =\mathcal T_m^{H,B}\,(f,\ell)^*_{\mathrm{gp}}
      \qquad m\geq1,
      $$
      where the two maps $(f,\ell)^*$ apply the same rule to quandle and
      group cochains, respectively. This proves naturality on cohomology.

        Finally, in degree two,
        $\Psi_2(x,y)  =[x|y]-[y|y^{-1}xy],
        ~ s_2=1.$
        It follows that $(\mathcal T_2c)(x,y)=y^{-1}\cdot\bigl(c(x,y)-c(y,y^{-1}xy)\bigr)=\gamma_c(x,y).$
        Therefore $\mathcal T^2_{G,A}=\Gamma_{G,A}$.
      \end{proof}

      \begin{remark}\label{rem:conj-higher-degree-three}
        For a normalized group $3$-cochain $f$, the above formula reads
        $$
        \begin{aligned}
          (\mathcal T_3f)(x,y,z)=-(yz)^{-1}\cdot\bigl(&
          f(x,y,z)-f(x,z,y*z)
          +f(y,z,(x*y)*z)\\
          &-f(y,x*y,z)+f(z,x*z,y*z)
          -f(z,y*z,(x*y)*z)\bigr).
        \end{aligned}
        $$
      Here $(x*y)*z=x^{yz}=z^{-1}y^{-1}xyz$.
      \end{remark}

\begin{example}
\label{ex:nonzero-degree-three-nontrivial-coefficients}
Let $\mathfrak A_4$ be the alternating group on four letters and let
$V_4\trianglelefteq\mathfrak A_4$ be its Klein four subgroup.  Choose the
quotient homomorphism
$$
  \chi\colon\mathfrak A_4\longrightarrow
  \mathfrak A_4/V_4\cong(\mathbb F_3,+)
$$
so that $\chi((123))=1$, and put
$G=\mathfrak A_4\times\mathbb F_3\times\mathbb F_3$.
For $g=(\sigma,s,t)\in G$, write
$g_1=\chi(\sigma)$, $g_2=s$, and $g_3=t$.
Thus $(gh)_i=g_i+h_i$ for $i=1,2,3$.

Let $A=\mathbb F_3e\oplus\mathbb F_3v$, and define
$L\in\operatorname{End}_{\mathbb F_3}(A)$ by
$L(e)=0$ and $L(v)=e$.  Since $L^2=0$, $  \mu(g)=\operatorname{id}_A+g_1L$
defines a left $G$-module structure.  It is nontrivial.  In fact, the
extension of $G$-modules
$0\to\mathbb F_3e\to A\to\mathbb F_3\to0$ does not split:
every lift $v+ce$ of the quotient generator is moved by an element with
first coordinate $1$.  Moreover, the fixed subspace is exactly $\mathbb F_3e$. Every one-dimensional submodule lies in this fixed subspace, since each $\mu(g)$ is unipotent. Hence $A$ cannot be a direct sum of two one-dimensional submodules, so it is indecomposable.

For $r\in\mathbb F_3$, set $b(r)=r(r-1)/2$, with division interpreted
in $\mathbb F_3$, and define
$$
  \zeta(g)=g_1v+b(g_1)e,
  \qquad
  f(g,h,k)=h_2k_3\,\zeta(g).
$$
The identity $b(r+s)=b(r)+b(s)+rs$ gives
$\zeta(gh)=\zeta(g)+\mu(g)\zeta(h)$.
The cochain $f$ is normalized, and \eqref{eq:group-differential} gives
$$
  (\delta_G^3f)(g,h,k,\ell)=k_2\ell_3\bigl(\mu(g)\zeta(h)-\zeta(gh)+\zeta(g)\bigr)=0.
$$
Consequently, $\psi:=\mathcal T_3f$, defined by \eqref{eq:conj-higher-cochain-map}, is a normalized quandle $3$-cocycle by Theorem~\ref{thm:conj-higher-comparison}.

There is also an explicit formula for $\psi$.  Put
$$
  D(g,h,k)=\det\begin{pmatrix}
    g_1&g_2&g_3\\ h_1&h_2&h_3\\ k_1&k_2&k_3
  \end{pmatrix},
  \qquad
  E(g,h,k)=\det\begin{pmatrix}
    b(g_1)&g_2&g_3\\ b(h_1)&h_2&h_3\\ b(k_1)&k_2&k_3
  \end{pmatrix}.
$$
All three coordinate functions are invariant under conjugation.
Therefore the formula in Remark~\ref{rem:conj-higher-degree-three} gives
\begin{equation}
\label{eq:nontrivial-coefficients-degree-three}
  \psi(g,h,k)=-D(g,h,k)v+ \bigl((h_1+k_1)D(g,h,k)-E(g,h,k)\bigr)e.
\end{equation}

We show that $[\psi]\ne0$.  Take $x=((123),0,0),~y=(1,1,0),~  z=(1,0,1).$
These elements commute, and
\eqref{eq:nontrivial-coefficients-degree-three} gives
$\psi(x,y,z)=-v$.
On the induced Beck module $\cJ_{G,A}$, the structure maps are
$$
  \alpha_{g,h}=\operatorname{id}_A-h_1L,
  \qquad
  \beta_{g,h}=g_1L.
$$
For every $F\in C_Q^2(\operatorname{Conj}(G);\cJ_{G,A})$,
the differential \eqref{eq:higher-beck-differential} at the commuting triple $(x,y,z)$ consequently
reduces to
$$
  (\delta_Q^2F)(x,y,z)=-L\bigl(F(y,z)\bigr)
  \in\mathbb F_3e.
$$
Since $-v\notin\mathbb F_3e$, the cocycle $\psi$ is not a coboundary.
Hence $\mathcal T^3_{G,A}[f]=[\psi]\ne0  \in
  H_Q^3(\operatorname{Conj}(G);\cJ_{G,A}).$
The coefficient group $A$ has nine elements and is
indecomposable as a $G$-module. The associated Beck module
$\mathcal J_{G,A}$ is, however, decomposable in the full
category of Beck modules, where direct summands need not
be homogeneous.
\end{example}

    \begin{remark}
      On the complexes truncated in positive degrees, the degree-one
      map is  $\operatorname{Der}(G,A)\to H_{Q,+}^1(\operatorname{Conj}(G); \cJ_{G,A})$, $z\mapsto z$. It need not descend from $H_{\mathrm{gp}}^1(G;A)$ because
      principal group derivations need not map to zero.
    \end{remark}
    \medskip

\section{Automorphism lifts and generalized Alexander families}\label{Automorphism lifts and generalized Alexander families}
\subsection{Wells obstructions and cyclic lifts}
The classical Wells obstruction measures whether a compatible pair of automorphisms of the kernel and quotient lifts to a chosen group extension \cite{MR0272898,MR2671802}. A quandle analogue for abelian quandle extensions with trivial coefficients was obtained by Bardakov--Singh  \cite[Theorem~6.6]{MR4282648}; a corresponding sequence for symmetric quandles with generalized coefficient modules appears in  \cite[Theorem~6.12]{MR5105483}.
A related Wells sequence for central extensions of linear cycle sets,
and its relation to the sequence for their underlying abelian groups,
is established in \cite{MR4467017}.

\begin{definition}\label{def:compatible-pair}
A pair $(\varphi,\theta)\in\operatorname{Aut}(G)\times
\operatorname{Aut}(A)$ is compatible with $\mu$ if
\begin{eqnarray}
\theta(g\cdot a)
=\varphi(g)\cdot\theta(a)
\label{eq:compatibility}
\end{eqnarray}
for all $g\in G$ and $a\in A$. Equivalently,
$\theta\mu(g)\theta^{-1}=\mu(\varphi(g))$. The group of compatible
pairs is

$$
C_\mu
=\{(\varphi,\theta)\in\operatorname{Aut}(G)\times
\operatorname{Aut}(A):
\theta\mu(g)\theta^{-1}=\mu(\varphi(g))
\text{ for all }g\in G\}.
$$

\end{definition}

\begin{definition}\label{def:equivariant-extension}
Fix $(\varphi,\theta)\in C_\mu$. A
\textit{$(\varphi,\theta)$-equivariant extension} is an extension
$\mathcal E$ as in Section \ref{eq:abstract-group-extension}, together with an
automorphism $\widetilde\varphi\in\operatorname{Aut}(E)$ such that
\begin{eqnarray}
p\widetilde\varphi
=\varphi p,
\qquad
\widetilde\varphi\iota=\iota\theta.
\label{eq:lift-diagram}
\end{eqnarray}
An equivalence
$(\mathcal E,\widetilde\varphi)\to
(\mathcal E',\widetilde\varphi')$ is an equivalence
$F\colon\mathcal E\to\mathcal E'$ of extensions satisfying
$F\widetilde\varphi=\widetilde\varphi'F$.
\end{definition}

\begin{theorem}
\label{thm:wells-lifting-criterion}
Let $\mathcal E$ be represented by
$c\in Z^2_{\mathrm{gp}}(G;A)$, and let
$(\varphi,\theta)\in C_\mu$.  Define
\begin{equation}\label{eq:transformed-cocycle}
c^{(\varphi,\theta)}(g,h)
=\theta^{-1}\!\bigl(c(\varphi(g),\varphi(h))\bigr).
\end{equation}
Then $c^{(\varphi,\theta)}$ is a normalized cocycle in
$Z^2_{\mathrm{gp}}(G;A)$, and the following are equivalent:
\begin{enumerate}
\item there exists $\widetilde\varphi\in\Aut(E)$ satisfying \ \eqref{eq:lift-diagram};
\item $[c^{(\varphi,\theta)}]=[c]$ in
$H^2_{\mathrm{gp}}(G;A)$;
\item there is a normalized map $d\colon G\to A$ such that
\begin{equation}\label{eq:lift-cochain-identity}
\theta(c(g,h))+d(gh)
=d(g)+\varphi(g)\cdot d(h)
+c(\varphi(g),\varphi(h)),
\end{equation}
for all $g,h\in G$.
\end{enumerate}
When these conditions hold, in crossed-product
coordinates  $E\cong E_c$, every lift is uniquely of the form
\begin{equation}\label{eq:lift-coordinate-unified}
\widetilde\varphi_d(a,g)
=\bigl(\theta(a)+d(g),\varphi(g)\bigr).
\end{equation}
Thus the obstruction is
\begin{equation}\label{eq:wells-obstruction}
\omega_{\mathcal E}(\varphi,\theta)
=[c^{(\varphi,\theta)}-c]
\in H^2_{\mathrm{gp}}(G;A)
\end{equation}
and the pair
$(\varphi,\theta)$ is induced by an automorphism of $E$ if and only if
$\omega_{\mathcal E}(\varphi,\theta)=0$.
\end{theorem}

Let $\operatorname{Aut}_A(E)$ be the group of automorphisms of $E$ that
preserve $\iota(A)$ setwise. Recall from \eqref{eq:group-derivations} that
$Z_{\mathrm{gp}}^1(G;A)=\operatorname{Der}(G,A)$.

The Wells criterion is equivalently the exactness, at
$\operatorname{Aut}_A(E)$ and $C_\mu$, of the pointed sequence
\begin{eqnarray}
1\longrightarrow Z^1_{\mathrm{gp}}(G;A)
\longrightarrow\operatorname{Aut}_A(E)
\longrightarrow C_\mu
\xrightarrow{\omega_{\mathcal E}}
H^2_{\mathrm{gp}}(G;A).
\label{eq:wells-sequence}
\end{eqnarray}
The last arrow in \eqref{eq:wells-sequence} is a crossed homomorphism.
Use the usual composition law
$$
(\varphi,\theta)(\psi,\eta)=(\varphi\circ\psi,\theta\circ\eta)
$$
on $C_\mu$. The twist \eqref{eq:transformed-cocycle} induces a right
action on $H_{\mathrm{gp}}^2(G;A)$: its cochain operators satisfy
$(c^p)^q=c^{pq}$ and commute with $\delta_G$. Consequently,
the obstruction defined in \eqref{eq:wells-obstruction} satisfies
\begin{equation}\label{eq:wells-right-cocycle}
\omega_{\mathcal E}(pq)
  =\omega_{\mathcal E}(p)^q+\omega_{\mathcal E}(q),
\qquad p,q\in C_\mu,
\end{equation}
because $c^{pq}-c=(c^p-c)^q+(c^q-c).$
Thus $\omega_{\mathcal E}$ is a right $1$-cocycle for this action;
it need not be an ordinary group homomorphism. Its zero set is the
stabilizer of the extension class $[c]$.
This is the abelian-kernel case of the sequence constructed by Wells
\cite{MR0272898}; for the explicit cohomological form of the obstruction
and further discussion, see \cite[\S2]{MR2671802} and
\cite[Chapter~2]{PassiSinghYadav2018}.

\medskip
\subsection{Cyclic equivariant cohomology and lifted extensions}

Fix a compatible pair $(\varphi,\theta)\in C_\mu$.

\begin{definition}\label{def:eq-group-cohomology}
A normalized \textit{$(\varphi,\theta)$-equivariant group
$2$-cocycle} is a pair $(c,d)$ of normalized maps $ c\colon G\times G\to A,
\text{ and } d\colon G\to A,$
such that $c$ satisfies  \eqref{eq:group-cocycle} and $(c,d)$ satisfies   \eqref{eq:lift-cochain-identity}.  Two pairs $(c,d)$ and $(c',d')$ are
cohomologous if there is a normalized $v\colon G\to A$ with
\begin{align}
c'(g,h)&=c(g,h)+v(g)+g\cdot v(h)-v(gh),
\label{eq:eq-change-c}\\
d'(g)&=d(g)+\theta(v(g))-v(\varphi(g)).
\label{eq:eq-change-d}
\end{align}
The quotient group is denoted
$H^2_{\mathrm{eq}}(G,A;\varphi,\theta)$.
\end{definition}

The following is the infinite-cyclic specialization of the
classification of equivariant extensions
\cite[Theorems~4.1(iv) and~4.2]{MR1924710}.

\begin{theorem}\label{rev:cyclic-classification}
The group $H^2_{\mathrm{eq}}(G,A;\varphi,\theta)$ classifies
extensions with abelian kernel $A$ inducing the prescribed
$G$-action, together with a specified $(\varphi,\theta)$-lift,
up to equivalence preserving that lift. The forgetful
homomorphism
$$
q\colon H^2_{\mathrm{eq}}(G,A;\varphi,\theta)
\longrightarrow H^2_{\mathrm{gp}}(G;A),
\qquad [c,d]\longmapsto[c],
$$
has image
$$
\operatorname{im}(q)=
\{[c]\in H^2_{\mathrm{gp}}(G;A):
[c^{(\varphi,\theta)}]=[c]\}.
$$
\end{theorem}
\begin{proof}
The crossed product $E_c$ and the automorphism
$\widetilde\varphi_d(a,g)=(\theta(a)+d(g),\varphi(g))$
give the extension associated with $(c,d)$. Conversely, a normalized
section of an extension with a chosen lift determines $c$ and $d$
by the factor-set identity and
$$
\widetilde\varphi(s(g))=\iota(d(g))s(\varphi(g)).
$$
Replacing $s(g)$ by $\iota(v(g))s(g)$ changes the pair to
$(c+\delta_Gv,d+\theta v-v\varphi)$. The map
$E_{c+\delta_Gv}\to E_c$, $(a,g)\mapsto(a+v(g),g)$,
intertwines the corresponding lifts. Every extension equivalence
has this form. This proves the classification, and the formula for
$\operatorname{im}(q)$ follows from the Wells criterion.
\end{proof}

Let $C_\infty=\langle t\rangle\cong\mathbb Z$ act on $G$ and $A$
through $\varphi$ and $\theta$. A specified lift defines a
unique $C_\infty$-action on the extension. The equivariant
extension classification therefore identifies
$$
H^2_{\mathrm{eq}}(G,A;\varphi,\theta)
\cong H_{C_\infty}^2(G;A).
$$
Here $H_{C_\infty}^2(G;A)$ denotes the cohomology of groups
with operators defined in Section~\ref{subsec:full-equivariant}.

\begin{remark}
Fix an integer $m\geq 1$, and suppose that
$\varphi^m=\operatorname{id}_G$ and
$\theta^m=\operatorname{id}_A$.
The chosen lift defines an action of $C_m$ precisely when
$\widetilde{\varphi}_d^{\,m}=\operatorname{id}_E$,
equivalently when
\begin{eqnarray}
\sum_{j=0}^{m-1}
\theta^{m-1-j}\!\bigl(d(\varphi^j(g))\bigr)=0
\qquad \text{for every }g\in G.
\label{eq:finite-cyclic-coherence}
\end{eqnarray}
Thus the existence of one lift and coherence with a prescribed finite
cyclic action are distinct conditions.
\end{remark}
\medskip
\subsection{Equivariant extension cocycles}
Let $K$ be a group, let $ \rho:K\longrightarrow\Aut(G), \text{ and }
u:K\longrightarrow\Aut(A)$  be actions, and assume
\begin{equation}\label{eq:family-semilinearity}
u_k(g\cdot a)=\rho_k(g)\cdot u_k(a)
\qquad \text{ for all }k\in K,\ g\in G,\ a\in A.
\end{equation}
Thus each $(\rho_k,u_k)$ is a compatible pair in the sense of \eqref{eq:compatibility}.

\begin{definition}\label{def:k-equivariant-pair}
A \textit{$K$-equivariant extension cocycle} is a normalized group
$2$-cocycle $c:G\times G\to A$ together with normalized maps
$d_k:G\to A$, one for each $k\in K$, such that $d_1=0$ and
\begin{align}
u_k(c(g,h))+d_k(gh)
&=d_k(g)+\rho_k(g)\cdot d_k(h)
+c(\rho_k(g),\rho_k(h)),
\label{eq:k-lift-identity}\\
d_{k\ell}(g)
&=u_k(d_\ell(g))+d_k(\rho_\ell(g)).
\label{eq:k-coherence}
\end{align}
Two pairs $(c,d)$ and $(c',d')$ are equivalent if there is a normalized
map $v:G\to A$ such that
\begin{align}
c'&=c+\delta_Gv,\label{eq:k-pair-equivalence-c}\\
d'_k(g)&=d_k(g)+u_k(v(g))-v(\rho_k(g)).
\label{eq:k-pair-equivalence-d}
\end{align}
The quotient under pointwise addition is denoted $  H^2_{\mathrm{eq}}(G,A;K).$  The actions $\rho$ and $u$ are fixed in this notation.
\end{definition}

The following proposition is the explicit cocycle description of the
classical classification of equivariant group extensions; see
\cite{MR1894065,MR1924710}. For completeness, we present its proof.

\begin{proposition}\label{prop:k-equivariant-classification}
Let $ \rho\colon K\to\Aut(G), \text{ and }
u\colon K\to\Aut(A)$  satisfy \eqref{eq:family-semilinearity}.
Then $H^2_{\mathrm{eq}}(G,A;K)$ classifies, up to equivariant
extension equivalence, extensions with abelian kernel $A$
$$
1\longrightarrow A\longrightarrow E\longrightarrow G
\longrightarrow 1
$$
inducing the prescribed $G$-action $\mu$ on $A$, as in
\eqref{eq:abstract-group-extension}, and equipped
with a $K$-action by group automorphisms inducing $\rho$ on
$G$ and $u$ on $A$.

If $(c,d)$ is a $K$-equivariant cocycle pair, the corresponding
$K$-action on $E_c=A\times_cG$ is
\begin{equation}\label{eq:k-action-on-extension}
\widetilde\rho_k(a,g)
=
\bigl(u_k(a)+d_k(g),\rho_k(g)\bigr).
\end{equation}
\end{proposition}

\begin{proof}
For the maps in \eqref{eq:k-action-on-extension}, the
crossed-product multiplication and semilinearity show that
multiplicativity is equivalent to \eqref{eq:k-lift-identity}.
Similarly,
$\widetilde\rho_k\widetilde\rho_\ell=\widetilde\rho_{k\ell}$
is equivalent to \eqref{eq:k-coherence}.
These are the defining identities, and $d_1=0$ makes
$\widetilde\rho_{k^{-1}}$ the inverse of $\widetilde\rho_k$.

Conversely, a normalized section of an equivariant extension
defines $c$ and $d$ by
$$
s(g)s(h)=\iota(c(g,h))s(gh),\qquad
\widetilde\rho_k(s(g))=\iota(d_k(g))s(\rho_k(g)).
$$
Applying $\widetilde\rho_k$ to the first identity gives the
lift identity; applying the action law to $s(g)$ gives coherence.
A section change $s'(g)=\iota(v(g))s(g)$ gives
\eqref{eq:k-pair-equivalence-c}--\eqref{eq:k-pair-equivalence-d}.
Conversely, these relations make
$E_{c'}\to E_c$, $(a,g)\mapsto(a+v(g),g)$,
an equivariant extension equivalence. They therefore identify
exactly the equivalent equivariant extensions.
\end{proof}

\medskip
\subsection{Coherent group actions and family comparisons}
\label{sec:family}

For $k\in K$, define
\begin{equation}\label{eq:k-family-operation}
x*^{\,k}y=\rho_{k^{-1}}(xy^{-1})y.
\end{equation}
These operations form a $K$-family of generalized Alexander
quandles. Its associated quandle is $X_\rho=G\times K$ with operation
\begin{equation}\label{eq:associated-family-quandle}
(x,r)*(y,k)
=
\bigl(
\rho_{k^{-1}}(xy^{-1})y,
k^{-1}rk
\bigr).
\end{equation}
This is the associated-quandle construction for a $K$-family
\cite[Section~2]{MR3275740}.

For $(x,r),(y,k)\in X_\rho$, define
\begin{align}
\alpha_{(x,r),(y,k)}(a)
&=u_{k^{-1}}(a),
\label{eq:family-alpha}\\
\beta_{(x,r),(y,k)}(b)
&=
\rho_{k^{-1}}(xy^{-1})
\cdot\bigl(b-u_{k^{-1}}(b)\bigr),
\label{eq:family-beta}
\end{align}
and, for a $K$-equivariant cocycle pair $(c,d)$, define
\begin{equation}\label{eq:family-cocycle}
\begin{aligned}
\Sigma_{c,d}((x,r),(y,k))
={}d_{k^{-1}}(xy^{-1})
 -u_{k^{-1}}\!\bigl(c(xy^{-1},y)\bigr)+c\bigl(\rho_{k^{-1}}(xy^{-1}),y\bigr).
\end{aligned}
\end{equation}

\begin{theorem}
\label{thm:family-comparison}
The maps \eqref{eq:family-alpha} and \eqref{eq:family-beta}
define a homogeneous Beck module $\cA_{\rho,u}$ over $X_\rho$.  For every $K$-equivariant cocycle pair $(c,d)$,
$\Sigma_{c,d}$ is a quandle $2$-cocycle with coefficients in
$\cA_{\rho,u}$. Moreover, $[c,d]\longmapsto[\Sigma_{c,d}]$  induces a group homomorphism
\begin{equation}\label{eq:family-comparison-map}
\Xi_{\rho,u}\colon
H^2_{\mathrm{eq}}(G,A;K)
\longrightarrow
H_Q^2(X_\rho;\cA_{\rho,u}).
\end{equation}
\end{theorem}
\begin{proof}
Let $(c,d)$ be an equivariant cocycle pair and write
$s(g)=(0,g)$ in $E_c$. For $e=\iota(a)s(x)$ and
$f=\iota(b)s(y)$, the factor-set identity gives
$$
ef^{-1}=\iota\!\left(a-xy^{-1}\cdot b-c(xy^{-1},y)\right)s(xy^{-1}).
$$
Applying $\widetilde\rho_{k^{-1}}$ and multiplying by $f$ gives
\begin{align*}
\widetilde\rho_{k^{-1}}(ef^{-1})f=\iota\!\left(
u_{k^{-1}}(a)
+\rho_{k^{-1}}(xy^{-1})\cdot
\bigl(b-u_{k^{-1}}(b)\bigr)
+\Sigma_{c,d}((x,r),(y,k))
\right)\cdot s\!\left(\rho_{k^{-1}}(xy^{-1})y\right).
\end{align*}
The coherent action on $E_c$ makes its associated operation on
$E_c\times K$ a quandle operation. For $(c,d)=(0,0)$, the displayed
formula has zero constant term and invertible first coefficient
$u_{k^{-1}}$. Lemma \ref{lem:affine} therefore proves the Beck-module
identities. For arbitrary $(c,d)$, the same lemma proves that
$\Sigma_{c,d}$ is a quandle cocycle. Its diagonal normalization also
follows directly from $c(1,x)=d_k(1)=0$.

If $c'=c+\delta_Gv$ and $d'_k=d_k+u_kv-v\rho_k$, set
$V(x,r)=v(x)$. Substitution yields
\begin{align*}
\Sigma_{c',d'}((x,r),(y,k))
-\Sigma_{c,d}((x,r),(y,k))
={}&u_{k^{-1}}v(x)+\rho_{k^{-1}}(xy^{-1})\cdot
\bigl(v(y)-u_{k^{-1}}v(y)\bigr)-v\!\left(\rho_{k^{-1}}(xy^{-1})y\right)\\
={}&(\delta_QV)((x,r),(y,k)).
\end{align*}
Hence the assignment descends to cohomology. It is additive because
$\Sigma_{c,d}$ is linear in $(c,d)$.
\end{proof}

\begin{remark}
	\label{rem:inner-diagonal-coefficients}
	Let $K=G$, $\rho_k(x)=kxk^{-1}$, and $u_k=\mu(k)$.
	The map
	$i\colon\operatorname{Conj}(G)\to X_\rho$,
	$i(x)=(x,x)$, is a quandle embedding.
	For $\mathcal F=i^*\mathcal A_{\rho,\mu}$,
	\eqref{eq:family-alpha}--\eqref{eq:family-beta} give
	\begin{equation}
		\label{eq:inner-diagonal-coefficients}
		\alpha^{\mathcal F}_{x,y}=\mu(y^{-1}),
		\qquad
		\beta^{\mathcal F}_{x,y}
		=\mu(y^{-1}x)\bigl(\operatorname{id}_A-\mu(y^{-1})\bigr).
	\end{equation}
	By Corollary~\ref{cor:conj-specialization}, the conjugation
	module $\mathcal J_{G,A}$ has the same $\alpha$-maps and
	$\beta^{\mathcal J}_{x,y}	=\mu(y^{-1})(\mu(x)-\operatorname{id}_A)$.
	
	These modules are isomorphic over the identity of
	$\operatorname{Conj}(G)$ exactly when the action on $A$ is
	trivial. Indeed, an isomorphism $\eta$ would satisfy
	$$
	\eta_1\mu(y^{-1})
	\bigl(\operatorname{id}_A-\mu(y^{-1})\bigr)=0
	$$
	by compatibility with $\beta$ at $x=1$.
	Invertibility of $\eta_1$ and $\mu(y^{-1})$ forces
	$\mu(y)=\operatorname{id}_A$ for every $y$.
	The converse is immediate.
	
	Thus diagonal restriction does not identify the coefficient
	modules for a nontrivial action. The comparison sources also
	differ: the family construction uses operator-group cohomology,
	whereas the conjugation construction uses positive group
	cochains.
\end{remark}

\begin{proposition}\label{rev:family-realization}
For an equivariant cocycle pair $(c,d)$, the extension
represented by $\Sigma_{c,d}$ is isomorphic over $X_\rho$ to
the associated quandle $E_c\times K\to G\times K$.
In coordinates the isomorphism is
$$
A\times(G\times K)\longrightarrow(A\times G)\times K,
\qquad(a,(x,r))\longmapsto((a,x),r).
$$
\end{proposition}
\begin{proof}
The general coordinate calculation in the preceding theorem
shows that this bijection preserves the operation and the
projection to $G\times K$.
\end{proof}

\begin{corollary}
\label{cor:single-alexander-comparison}
Let $G$ be a group, $A$ a left $G$-module, and let
$\varphi\in\Aut(G)$ and $\theta\in\Aut(A)$ satisfy
$\theta(g\cdot a)=\varphi(g)\cdot\theta(a)$.
Then $\Alex(G,\varphi)$ carries a homogeneous Beck module
$\mathcal A_{\varphi,\theta}$ with
\begin{equation}
\label{eq:alex-beck-coefficients}
\alpha_{x,y}(a)=\theta(a),\qquad
\beta_{x,y}(b)=\varphi(xy^{-1})\cdot(b-\theta(b)).
\end{equation}
For a normalized equivariant cocycle pair $(c,d)$, the map
\begin{equation}\label{eq:alex-extension-cocycle}
\begin{aligned}
\sigma_{c,d}(x,y)
={}&d(xy^{-1})-\theta\bigl(c(xy^{-1},y)\bigr)+c\bigl(\varphi(xy^{-1}),y\bigr)
\end{aligned}
\end{equation}
is a quandle $2$-cocycle with coefficients in
$\mathcal A_{\varphi,\theta}$, and the assignment
$[c,d]\mapsto[\sigma_{c,d}]$ induces a homomorphism
$$
\Phi_{\varphi,\theta}\colon
H^2_{\mathrm{eq}}(G,A;\varphi,\theta)
\longrightarrow
H_Q^2\bigl(\Alex(G,\varphi);\mathcal A_{\varphi,\theta}\bigr).
$$
The associated affine extension is the generalized Alexander
quandle of the corresponding group extension equipped with the
chosen lift.
\end{corollary}

\begin{proof}
Let $K=\langle s\rangle\cong\mathbb Z$ act by
$\rho_s=\varphi^{-1}$ and $u_s=\theta^{-1}$, and let $s$
act on the extension by $\widetilde\varphi_d^{-1}$.
Then $\widetilde\rho_{s^{-1}}=\widetilde\varphi_d$, so
$d_{s^{-1}}=d$. Restricting the family construction to
$G\times\{s\}$ gives the displayed formulas and the extension
$\operatorname{Alex}(E_c,\widetilde\varphi_d)$.
\end{proof}

\begin{corollary}
For $k\in K$, the map
$i_k\colon\operatorname{Alex}(G,\rho_{k^{-1}})
\longrightarrow X_\rho, \text{ defined by } i_k(x)=(x,k),$
identifies its domain with the subquandle $G\times\{k\}$.
Under this identification,
$i_k^*\mathcal A_{\rho,u}=\mathcal A_{\rho_{k^{-1}},u_{k^{-1}}}$.
The homomorphism
$$
F_k\colon H^2_{\mathrm{eq}}(G,A;K)
\longrightarrow
H^2_{\mathrm{eq}}(G,A;\rho_{k^{-1}},u_{k^{-1}}),
\text{ defined by } F_k[c,d]=[c,d_{k^{-1}}],
$$
satisfies
$$
i_k^*\Xi_{\rho,u}
=\Phi_{\rho_{k^{-1}},u_{k^{-1}}}\circ F_k.
$$
\end{corollary}
\begin{proof}
The identity
$(x,k)*(y,k)=(\rho_{k^{-1}}(xy^{-1})y,k)$
identifies the quandle operations. The lift and section-change
identities for $d_{k^{-1}}$ show that $F_k$ is well defined.
Restricting the family coefficient maps and factor set gives
the single-automorphism formulas, proving the displayed identity.
\end{proof}

\begin{remark}
The component comparisons come from a single action only when
the chosen lifts satisfy
$\widetilde\rho_k\widetilde\rho_\ell=\widetilde\rho_{k\ell}$;
separate compatible lifts need not satisfy this condition.
\end{remark}

\begin{remark}
The groups $\{x\}\times K$, with $(x,r)(x,k)=(x,rk)$,
make $X_\rho$ a multiple conjugation quandle \cite{MR3613433}.
The cohomology in \cite{MR3613433} also records these partial group
operations; our target is the Beck-module cohomology of the
underlying quandle.
\end{remark}

\medskip
\subsection{The central-inner specialization}
Suppose $A$ has trivial $G$-action and fix $\zeta\in G$. Put
$\varphi_\zeta(g)=\zeta^{-1}g\zeta$ and $\theta=\id_A$.
Conjugation by any lift of $\zeta$ in a central extension gives a
compatible lift of $\varphi_\zeta$. It is independent of that lift
because the kernel is central.

\begin{proposition}\label{prop:inner-recovery}
The canonical conjugation lift defines a homomorphism
\begin{equation}\label{eq:inner-J}
J_\zeta:H^2_{\mathrm{gp}}(G;A)\longrightarrow
H^2_{\mathrm{eq}}(G,A;\varphi_\zeta,\id_A),\qquad
[c]\longmapsto[c,d_{\zeta,c}],
\end{equation}
where
\begin{equation}\label{eq:inner-defect}
d_{\zeta,c}(g)=c(g,\zeta)-c(\zeta,\varphi_\zeta(g)).
\end{equation}
It satisfies $qJ_\zeta=\id$.
\end{proposition}
\begin{proof}
By \eqref{eq:crossed-product}, the trivial $G$-action
makes $E_c$ a central extension.
Conjugation by a lift of $\zeta$ is independent of the
chosen lift, since any two lifts differ by an element
of the central subgroup $\iota(A)$.
It therefore defines a canonical
$(\varphi_\zeta,\mathrm{id}_A)$-lift.

Take the normalized section $s(g)=(0,g)$.
Applying \eqref{eq:factor-set} to $(g,\zeta)$ and
$(\zeta,\varphi_\zeta(g))$, and using
$g\zeta=\zeta\varphi_\zeta(g)$, gives
$$
s(\zeta)^{-1}s(g)s(\zeta)=  \iota\!\left(d_{\zeta,c}(g)\right)s(\varphi_\zeta(g)),
$$
where $d_{\zeta,c}$ is defined by
\eqref{eq:inner-defect}.
The lift criterion therefore shows that
$(c,d_{\zeta,c})$ is an equivariant cocycle pair.

If $c'=c+\delta_Gv$, then
\begin{equation}\label{eq:central-defect-change}
\begin{aligned}
d_{\zeta,c'}(g)-d_{\zeta,c}(g)=(\delta_Gv)(g,\zeta)-(\delta_Gv)(\zeta,\varphi_\zeta(g))=v(g)-v(\varphi_\zeta(g)),
\end{aligned}
\end{equation}
by \eqref{eq:group-coboundary}.
Together with
\eqref{eq:eq-change-c}--\eqref{eq:eq-change-d},
this proves that $J_\zeta$ is well defined.

Additivity follows from \eqref{eq:inner-defect}.
Finally, the forgetful homomorphism sends
$[c,d_{\zeta,c}]$ to $[c]$, so $qJ_\zeta=\mathrm{id}$.
\end{proof}

\begin{corollary}
The Bae--Carter--Kim comparison
\cite[Theorem~2.2]{MR4203539} is the composite
$\Phi_{\varphi_\zeta,\id_A}\circ J_\zeta$.
\end{corollary}
\begin{proof}
Since $\theta=\id_A$, the Beck-module structure
in Corollary \ref{cor:single-alexander-comparison} becomes $ \alpha^{\varphi_\zeta,\id_A}_{g,h}=\id_A,$ and $\beta^{\varphi_\zeta,\id_A}_{g,h}=0.$
Thus $\mathcal A_{\varphi_\zeta,\id_A}$ is the trivial homogeneous
Beck module.

Put $t=gh^{-1}$.  By \eqref{eq:alex-extension-cocycle},
\begin{align}
\sigma_{c,d_{\zeta,c}}(g,h)
={}&d_{\zeta,c}(t)-c(t,h)
+c(\varphi_\zeta(t),h)\notag\\
={}&c(t,\zeta)-c(\zeta,\varphi_\zeta(t))
-c(t,h)+c(\varphi_\zeta(t),h).
\label{eq:inner-comparison-compact}
\end{align}

We first rewrite the defect term. Applying \eqref{eq:group-cocycle}
to $(\zeta,\zeta^{-1},t)$ and
$(\zeta,\zeta^{-1}t,\zeta)$ gives $ d_{\zeta,c}(t)
=
-c(\zeta,\zeta^{-1})
+c(\zeta^{-1},t)
+c(\zeta^{-1}t,\zeta).$ Hence
\begin{equation}\label{eq:inner-comparison-expanded}
\begin{aligned}
\sigma_{c,d_{\zeta,c}}(g,h)
={}-c(\zeta,\zeta^{-1})+c(\zeta^{-1},t)
 +c(\zeta^{-1}t,\zeta)-c(t,h)+c(\zeta^{-1}t\zeta,h).
\end{aligned}
\end{equation}

To compare this with \cite[Theorem~2.2]{MR4203539}, apply
\eqref{eq:group-cocycle}, with trivial coefficients, successively to
$(\zeta^{-1}t,\zeta,h)$, $(\zeta^{-1},t,\zeta h)$,
$(t,h,h^{-1}\zeta h)$, and $(h,h^{-1},\zeta h)$.
Starting from \eqref{eq:inner-comparison-expanded}, these four
applications give
\begin{align*}
\sigma_{c,d_{\zeta,c}}(g,h)
 &=-c(\zeta,\zeta^{-1})+c(\zeta^{-1},t)
   +c(\zeta,h)+c(\zeta^{-1}t,\zeta h)-c(t,h)\\
 &=-c(\zeta,\zeta^{-1})+c(\zeta,h)
   +c(t,\zeta h)+c(\zeta^{-1},t\zeta h)-c(t,h)\\
 &=-c(\zeta,\zeta^{-1})+c(\zeta,h)
   +c(g,h^{-1}\zeta h)-c(h,h^{-1}\zeta h)+c(\zeta^{-1},t\zeta h)\\
 &=-c(\zeta,\zeta^{-1})+c(\zeta,h)
   +c(g,h^{-1}\zeta h)-c(h,h^{-1})+c(h^{-1},\zeta h)+c(\zeta^{-1},t\zeta h).
\end{align*}
Here $th=g$, and the last step uses $c(1,\zeta h)=0$.
Substituting $t=gh^{-1}$ gives
\begin{equation}\label{eq:bck-comparison-detailed}
\begin{aligned}
\sigma_{c,d_{\zeta,c}}(g,h)
={}&-c(h,h^{-1})-c(\zeta,\zeta^{-1})+c(\zeta,h)+c(h^{-1},\zeta h)+c(g,h^{-1}\zeta h)
  +c(\zeta^{-1},gh^{-1}\zeta h).
\end{aligned}
\end{equation}
This is precisely the cocycle denoted by $\Phi_\zeta(c)$ in
\cite[Theorem~2.2]{MR4203539}, written in additive notation.

Using Proposition \ref{prop:inner-recovery} for the canonical conjugation lift,
$\sigma_{c,d_{\zeta,c}}$ is the factor set of
$$
\Alex(E_c,\widetilde\varphi_\zeta)\longrightarrow \Alex(G,\varphi_\zeta),
$$
where $ \widetilde\varphi_\zeta(e)=s(\zeta)^{-1}es(\zeta).$
This is exactly the quandle extension constructed in
\cite[Theorem~2.3]{MR4203539}.  Its factor-set class is the comparison
class of \cite[Theorem~2.2]{MR4203539}.  Therefore $  \Phi_{\varphi_\zeta,\id_A}\circ J_\zeta$
is the Bae--Carter--Kim comparison homomorphism.
\end{proof}

\medskip
\subsection{Nosaka's degree-two specialization}
Let $M$ be a right $\Z[K]$-module, and equip $X=M\times K$
with the quandle operation $(a,g)*(b,h)=\bigl((a-b)\cdot h+b,\;h^{-1}gh\bigr).$
Let
$$
C_2^{\mathrm Q}(X;\Z) :=\Z[X\times X]\big/\langle(q,q):q\in X\rangle
$$
be the degree-two quandle chain group.
Put $C_2^{\mathrm{gp}}(M;\Z)=\Z\otimes_{\Z[M]}B_2(M)$,
using the bar complex of \eqref{eq:conj-bar-boundary} with trivial
coefficients, where $\Z$ is the trivial right $\Z[M]$-module.
This normalized group chain group is generated by symbols
$[m\mid n]$, with $m,n\in M$, subject to $[0\mid m]=[m\mid0]=0
\text{ for } m\in M.$
The diagonal right $K$-action is given by
$[m\mid n]\cdot k=[m\cdot k\mid n\cdot k].$
Its group of coinvariants is
$$
C_2^{\mathrm{gp}}(M;\Z)_K
:=  \frac{C_2^{\mathrm{gp}}(M;\Z)}
{\bigl\langle
[m\cdot k\mid n\cdot k]-[m\mid n]
:m,n\in M,\ k\in K
\bigr\rangle}.
$$
We write $\overline{\xi}$ for the coinvariant class of a chain
$\xi$.

The degree-two component of Nosaka's comparison, written in
the normalized bar complex
\cite[\S3, equations~(2) and~(4)]{MR3084434}, is the
homomorphism
\begin{equation}\label{eq:nosaka-degree-two-map}
\begin{aligned}
\phi_2^{\mathrm N}\colon
C_2^{\mathrm Q}(X;\Z)
&\longrightarrow C_2^{\mathrm{gp}}(M;\Z)_K,\\
\bigl((a,g),(b,h)\bigr)
&\longmapsto
\overline{[a-b\mid b]-[(a-b)\cdot h\mid b]}.
\end{aligned}
\end{equation}
This formula is extended $\Z$-linearly. It is well defined on
quandle chains, since a diagonal generator
$\bigl((a,g),(a,g)\bigr)$ maps to
$\overline{[0\mid a]-[0\mid a]}=0$.

Let $B$ be an abelian group, and let $c\colon M\times M\to B$
be a normalized $K$-invariant group $2$-cochain with trivial
coefficients. Normalization and $K$-invariance ensure that
$c$ induces a homomorphism
\[
\overline c\colon C_2^{\mathrm{gp}}(M;\Z)_K
\longrightarrow B,
\qquad
\overline c\bigl(\overline{[m\mid n]}\bigr)=c(m,n).
\]
Define
\[
(\phi_2^{\mathrm N})^*c
:=
\overline c\circ\phi_2^{\mathrm N}.
\]
Thus, on a pair of quandle elements,
\begin{equation}\label{eq:nosaka-pullback-evaluation}
\bigl((\phi_2^{\mathrm N})^*c\bigr)
\bigl((a,g),(b,h)\bigr)=c(a-b,b)-c((a-b)\cdot h,b).
\end{equation}

\begin{corollary}
\label{cor:nosaka-recovery}
Let $M$ be a right $\Z[K]$-module and let $B$ be an abelian
group on which both $M$ and $K$ act trivially. Regard $K$ as
acting on the additive group $M$ by $ \rho_k(m)=m\cdot k^{-1}.$
Let $c\colon M\times M\to B$ be a normalized group $2$-cocycle
satisfying $c(m\cdot k,n\cdot k)=c(m,n)
~ \text{ for all } m,n\in M,\ k\in K.$
Then $(c,0)$ is a $K$-equivariant cocycle pair, the induced
Beck module on $M\times K$ is the constant trivial module, and
\begin{equation}\label{eq:nosaka-sign}
\begin{aligned}
\Sigma_{c,0}((a,g),(b,h))
 &=c((a-b)\cdot h,b)-c(a-b,b)\\
 &=-\bigl((\phi_2^{\mathrm N})^*c\bigr)((a,g),(b,h)).
\end{aligned}
\end{equation}
Here $\phi_2^{\mathrm N}$ is the homomorphism defined in
\eqref{eq:nosaka-degree-two-map}, and its pullback is given by
\eqref{eq:nosaka-pullback-evaluation}.
\end{corollary}

\begin{proof}
For the pair $(c,0)$, the equivariance identity \eqref{eq:k-lift-identity} follows
from the assumed $K$-invariance of $c$, using
$\rho_k(m)=m\cdot k^{-1}$.
The coherence identity \eqref{eq:k-coherence} is automatic.
Since both coefficient actions are trivial, the family
coefficient maps \eqref{eq:family-alpha}--\eqref{eq:family-beta} give the constant trivial Beck module.

The identity
$\rho_{h^{-1}}(a-b)=(a-b)\cdot h$
and the family cocycle formula \eqref{eq:family-cocycle} give the first equality
in \eqref{eq:nosaka-sign}.
The second equality follows from the definition of
Nosaka's pullback \eqref{eq:nosaka-pullback-evaluation}.
\end{proof}

Corollary~\ref{cor:nosaka-recovery} is the trivial-coefficient case
of the degree-two identity established in
Remark~\ref{rem:cubical-degree-two}.

\medskip 
\section{Higher equivariant comparisons} \label{Higher equivariant comparisons}

  \subsection{Full equivariant cohomology}
  \label{subsec:full-equivariant}
  Fix groups $G$ and $K$ and an action
  $\rho:K\to\operatorname{Aut}(G)$.
  Let $\mathrm{Mod}_{G,K}$ denote the category of left
  $G$-modules $A$ equipped with a $K$-action
  $u:K\to\operatorname{Aut}(A)$ satisfying
  \eqref{eq:family-semilinearity}.
  Its morphisms are homomorphisms commuting with both actions.
   Equivalently, $\mathrm{Mod}_{G,K}
  \simeq  \mathbb Z[G\rtimes_\rho K]\text{-}\mathrm{Mod},  $
  where $(g,k)(h,\ell)=(g\rho_k(h),k\ell),$ and $(g,k)\cdot a=g\cdot u_k(a)$; it has enough injectives
  \cite[Theorem~2.2 and Corollary~2.3]{MR1894065}. When several coefficient modules occur simultaneously,
  we write $u_C$ for the $K$-action on a coefficient module
  $C$; otherwise, we suppress the subscript.  For $A\in\mathrm{Mod}_{G,K}$, let
  \begin{equation}\label{eq:equivariant-derivations}
  \begin{aligned}
    \Der_K(G,A)=\bigl\{z\colon G\to A:\;&
       z(gh)=z(g)+g\cdot z(h),\\
      &z(\rho_k(g))=u_k(z(g))\quad
       \text{for all }g,h\in G,\ k\in K\bigr\}.
  \end{aligned}
\end{equation}
  The equivariant cohomology of the $K$-group $G$ is defined by
  \cite{MR1894065}
  \begin{equation}\label{eq:full-equivariant-derived}
    H_K^1(G;A)=\Der_K(G,A),   \qquad  H_K^n(G;A)=  R^{\,n-1}\Der_K(G,-)(A)
    \quad(n\ge2).
  \end{equation}

We use a diagonal form of the Whitehead complex
\cite{MR1894065,MR0036759}. The normalized group cochains carry the
$K$-action
$$
  (k\cdot f)(g_1,\ldots,g_r)  =u_k f(\rho_k^{-1}(g_1),\ldots,\rho_k^{-1}(g_r)).
$$
This action commutes with the group differential
\eqref{eq:group-differential}. Put
\begin{equation}\label{eq:whitehead-bicomplex}
  W^{p,q}(G;A) :=C_{\mathrm{gp}}^q\!\left(K;C_{\mathrm{gp}}^{p+1}(G;A)\right),
  \qquad p,q\geq0,
\end{equation}
using normalized cochains in both group directions, including
$C_{\mathrm{gp}}^0(K;V)=V$. Define
\begin{equation}\label{eq:whitehead-total}
  \begin{aligned}
    W_K^0(G;A)&=0,\qquad
    W_K^n(G;A)=\bigoplus_{p+q=n-1}W^{p,q}(G;A)\quad n\geq1,\\
    D|_{W^{p,q}}&=\delta_G+(-1)^p\delta_K.
  \end{aligned}
\end{equation}
The commuting differentials in the two directions imply $D^2=0$.
Using the positive-degree convention of
\eqref{eq:positive-group-cohomology}, we also put
\begin{equation}\label{eq:strict-cohomology}
  H_{\mathrm{str},K}^n(G;A)
  :=H^n\!\left(C_{\mathrm{gp}}^{\geq1}(G;A)^K\right),
  \qquad n\geq1.
\end{equation}
In particular, $H_{\mathrm{str},K}^1(G;A)=\operatorname{Der}_K(G,A)$;
there is no quotient by principal derivations in this degree.

By \cite[\S2, Theorem~2.6]{MR1894065}, the Whitehead complex
\eqref{eq:whitehead-total} gives natural isomorphisms
\begin{equation}\label{eq:whitehead-identification}
	H^n(W_K^\bullet(G;A))\cong H_K^n(G;A),\qquad n\geq1,
\end{equation}
compatible with connecting homomorphisms, with the degree convention
of \eqref{eq:full-equivariant-derived}.

We shall also use the following consequence of injectivity.
Put $H=G\rtimes_\rho K$ and equip the normalized bar complex
of \eqref{eq:conj-bar-boundary} with the diagonal $K$-action
induced by $\rho$ on the group-ring coefficient and all bar entries.
Its differential and augmentation are $H$-equivariant.
For an injective $I\in\mathrm{Mod}_{G,K}$,
\eqref{eq:bar-cochain-identification} restricts to
$$
C_{\mathrm{gp}}^r(G;I)^K
\cong\operatorname{Hom}_{\mathbb Z[H]}(B_r(G),I),
\qquad r\geq1.
$$
Applying the exact functor $\operatorname{Hom}_{\mathbb Z[H]}(-,I)$
to the augmented bar complex therefore gives
\begin{equation}\label{eq:strict-injective-vanishing}
	H_{\mathrm{str},K}^n(G;I)=0\qquad(n\geq2).
\end{equation}

Since $\delta_K f=0$ for every strictly invariant cochain $f$,
inclusion in the row $q=0$ defines a natural cochain map
$C_{\mathrm{gp}}^{\geq1}(G;A)^K\longrightarrow W_K^\bullet(G;A)$.
Using \eqref{eq:whitehead-identification}, denote the induced maps by
\begin{equation}\label{eq:strict-to-whitehead}
	j_A^n\colon H_{\mathrm{str},K}^n(G;A)
	\longrightarrow H_K^n(G;A),\qquad n\geq1.
\end{equation}

In degree two, a total cochain is a pair $(c,e)$,
    where $c\in C_{\mathrm{gp}}^2(G;A)$ and $e\in C_{\mathrm{gp}}^1  \!\left(K;C_{\mathrm{gp}}^1(G;A)\right).$
    The cocycle equations are   $\delta_Gc=0,~
    (k\cdot c)-c=\delta_Ge_k, \text{ and }
    e_{k\ell}=e_k+k\cdot e_\ell. $
    A total coboundary arising from a normalized group
    $1$-cochain $v$ is $(\delta_Gv,\,(k\cdot v-v)_{k\in K}).$

    To compare these cochains with the extension data
    of Definition \ref{def:k-equivariant-pair}, use
    \begin{equation}\label{eq:whitehead-defect-coordinates}
      e_k(g)=d_k(\rho_k^{-1}(g)),
      \text{ and }
      d_k(g)=e_k(\rho_k(g)).
    \end{equation}
    Substitution into \eqref{eq:k-lift-identity}--\eqref{eq:k-pair-equivalence-d} gives exactly
    the preceding Whitehead cocycle and coboundary
    relations. Consequently, reindexing the mixed
    component induces a natural isomorphism $H_K^2(G;A)\cong H_{\mathrm{eq}}^2(G,A;K).$

    \begin{remark}
        When $C_\infty=\langle t\rangle$ acts through $(\varphi,\theta)$,
      the extension-defect cochain for $t$ is $d=d_t$. In the diagonal
      Whitehead convention, however, the mixed component  is $e_t(g)=d(\varphi^{-1}(g))$. More generally,
      $e_{t^r}(g)=d_{t^r}(\varphi^{-r}(g))$. Thus the two
      conventions give the same equivariant cohomology after the
      indicated reindexing.
    \end{remark}

    \medskip

    \subsection{The derived comparison}

    \begin{lemma}\label{lem:beck-coefficient-exact}
      For fixed $(G,K,\rho)$, the assignment $  A\longmapsto\cA_{\rho,u}$  is an exact functor from $\mathrm{Mod}_{G,K}$ to the category of
      Beck modules over $X_\rho$.  Consequently, for every short exact sequence
      $$
      0\longrightarrow A'
      \longrightarrow A
      \longrightarrow A''
      \longrightarrow0
      $$
      in $\mathrm{Mod}_{G,K}$, the associated normalized positive quandle cochain
      complexes form a short exact sequence. Put $\mathcal Q^n(A):=
      H_{Q,+}^n(X_\rho;\mathcal A_{\rho,u_A}),
       \text{ for } n\geq1.$
      Then $\{\mathcal Q^{r+1}\}_{r\geq0}$ is a cohomological
      $\delta$-functor in the compatible coefficient module.
    \end{lemma}

    \begin{proof}
      Each fibre of $\cA_{\rho,u}$ is the underlying abelian group $A$.
      A morphism in $\mathrm{Mod}_{G,K}$ commutes with both the $G$- and
      the $K$-actions, and therefore commutes with the structure maps
      $$
      \alpha_{(x,r),(y,k)}=u_{k^{-1}}
    \text{ and }
      \beta_{(x,r),(y,k)}(a)=\rho_{k^{-1}}(xy^{-1})
      \cdot\bigl(a-u_{k^{-1}}(a)\bigr).
      $$
      Thus a short exact sequence in $\mathrm{Mod}_{G,K}$ induces a
      fibrewise short exact sequence of Beck modules.

      The generalized quandle cochain groups are formed degreewise from
      these fibres, and therefore the corresponding cochain sequence is
      short exact in every degree. The usual long exact cohomology
      sequence then proves that $\{\mathcal Q^{r+1}\}_{r\geq0}$ is a cohomological
      $\delta$-functor.
    \end{proof}

      \begin{lemma}
        \label{lem:derived-degree-one}
        For $z\in\Der_K(G,A)$, define $ \tau_A(z)\in
        C_Q^1(X_\rho;\mathcal A_{\rho,u})$
        by
        $\tau_A(z)(x,r):=z(x).$
        Then $\tau_A(z)$ is a quandle $1$-cocycle with coefficients in
        $\cA_{\rho,u}$. Hence
        $$
        \tau_A\colon
        \Der_K(G,A)
        \longrightarrow
        H_{Q,+}^1(X_\rho;\cA_{\rho,u}),
        \text{ defined as }
        z\longmapsto[\tau_A(z)],
        $$
        is a natural homomorphism.
      \end{lemma}

      \begin{proof}
Let $(x,r),(y,k)\in X_\rho$ and put $q=\rho_{k^{-1}}(xy^{-1})$.
By the quandle coboundary formula,
$$
  (\delta_Q\tau_A(z))((x,r),(y,k))={}u_{k^{-1}}(z(x)) +q\cdot\bigl(z(y)-u_{k^{-1}}(z(y))\bigr)-z(qy).
$$
The derivation identity gives
$z(x)=z(xy^{-1})+xy^{-1}\cdot z(y)$.
Applying $u_{k^{-1}}$ and using
\eqref{eq:family-semilinearity} and $K$-equivariance yields
\[
  u_{k^{-1}}(z(x))=z(q)+q\cdot u_{k^{-1}}(z(y)).
\]
Substitution reduces the coboundary to
$z(q)+q\cdot z(y)-z(qy)=0$.
Naturality follows from the definition of $\tau_A$.
\end{proof}

\begin{theorem}\label{thm:derived-comparison}
  For fixed $G$, $K$, and $\rho$, there is a unique family
  of homomorphisms
  \begin{equation}\label{eq:derived-comparison}
    \Xi_{\rho,u}^{\,n}:H_K^n(G;A)  \longrightarrow  H_{Q,+}^n(X_\rho;\mathcal A_{\rho,u}), \qquad n\geq1,
  \end{equation}
  natural in the compatible coefficient module, such that
  $\Xi_{\rho,u}^{\,1}=\tau_A$ and the family commutes with
  the connecting homomorphisms associated with short exact
  sequences in $\mathrm{Mod}_{G,K}$.
\end{theorem}

  \begin{proof}
By \eqref{eq:full-equivariant-derived}, the functors
$\{H_K^{n+1}(G;-)\}_{n\geq0}$ form the universal cohomological
$\delta$-functor derived from $\operatorname{Der}_K(G,-)$.
By Lemma~\ref{lem:beck-coefficient-exact}, the functors
$\{H_{Q,+}^{n+1}(X_\rho;\mathcal A_{\rho,u})\}_{n\geq0}$ form a
cohomological $\delta$-functor in the compatible coefficient module.
The natural transformation $\tau_A$ of
Lemma~\ref{lem:derived-degree-one} therefore extends uniquely to a
morphism of these $\delta$-functors. This gives the asserted family.
\end{proof}
  For a compatible coefficient module $C$, write  $\Xi_C^n:=\Xi_{\rho,u_C}^{\,n}.$

  \begin{proposition}
    \label{prop:derived-degree-two}
    Under the canonical identification $H_K^2(G;A) \cong H_{\mathrm{eq}}^2(G,A;K)$,
    the degree-two component of Theorem
    \ref{thm:derived-comparison} coincides with the
    coherent-lift comparison: $\Xi_{\rho,u}^{\,2}[c,d]=[\Sigma_{c,d}].$
  \end{proposition}

  \begin{proof}
    Choose a short exact sequence in $\mathrm{Mod}_{G,K}: 0\longrightarrow A
    \longrightarrow I
    \longrightarrow A^{\mathrm{quo}}
    \longrightarrow0 $
    with $I$ injective. Since $  H_K^2(G;I)=0,$  every class of $H_K^2(G;A)$ is the connecting image of an element $\bar z\in\Der_K(G,A^{\mathrm{quo}}).$

    Choose a normalized set-theoretic lift $z\colon G\to I$
    of $\bar z$. Define
    \begin{align}
      c_z(g,h)
      &=
      z(g)+g\cdot z(h)-z(gh),
      \label{eq:derived-cz}\\
    d_{z,k}(g)&=u_{I,k}(z(g))-z(\rho_k(g)).
      \label{eq:derived-dz}
    \end{align}
    Since $\bar z$ is an equivariant derivation, both expressions map to
    zero in $A^{\mathrm{quo}}$ and hence take values in $A$. The pair $(c_z,d_z)$ is the extension-defect representative of the
    connecting class. With the diagonal action on group cochains,
    its Whitehead representative is $(c_z,e_z)$, where
    $$
  e_{z,k}(g)=d_{z,k}(\rho_k^{-1}(g))=u_{I,k}\!\left(z(\rho_k^{-1}(g))\right)-z(g).
    $$
  It follows from \eqref{eq:whitehead-defect-coordinates} that this pair is
  a Whitehead $2$-cocycle representing the same connecting class.
  To compare the two connecting maps, put $t=xy^{-1}$ and
  $q=\rho_{k^{-1}}(t)$.   Identifying $A$ with its image in $I$, we compute in $I$:
    $$
    \begin{aligned}
      \Sigma_{c_z,d_z}((x,r),(y,k))&=d_{z,k^{-1}}(t)
      -u_{I,k^{-1}}\!\left(c_z(t,y)\right)+c_z(q,y)\\
      &=  u_{I,k^{-1}}\!\left(z(x)\right)
      +q\cdot \left(z(y)-u_{I,k^{-1}}\!\left(z(y)\right)\right)
      -z(qy)\\
      &=(\delta_QV)((x,r),(y,k)),
    \end{aligned}
    $$
    where $V(x,r)=z(x)$. Here $
    V\in C_Q^1(X_\rho;\mathcal I_{\rho,u_I}),$
    and its image $\bar V \in
    C_Q^1(X_\rho;\mathcal A^{\mathrm{quo}}_{\rho,u_{A^{\mathrm{quo}}}})$ is given by $\bar V(x,r)=\bar z(x).$
    Thus $V$ is an $I$-valued lift of the cocycle defining
        $\tau_{A^{\mathrm{quo}}}(\bar z)$.
    Moreover, $\delta_QV$ takes values in $\cA_{\rho,u}$,
    so the definition of the quandle connecting homomorphism
    gives
    $$
    [\Sigma_{c_z,d_z}]=[\delta_QV]=\partial_Q\tau_{A^{\mathrm{quo}}}(\bar z) =\Xi_{\rho,u}^{\,2}(\partial_K\bar z).
    $$
    Since every class in $H_K^2(G;A)$ is of the form
    $\partial_K\bar z$, this proves $  \Xi_{\rho,u}^{\,2}[c,d]=[\Sigma_{c,d}].$
  \end{proof}

  \begin{proposition}
    \label{prop:derived-dimension-shifting}
    Let $0\longrightarrow A \longrightarrow I  \longrightarrow A^{\mathrm{quo}}  \longrightarrow0$  be exact in $\mathrm{Mod}_{G,K}$ with $I$ injective. If $n\ge2$ and $\eta\in H_K^{n-1}(G;A^{\mathrm{quo}}),$
    then $\Xi_A^n(\partial_K\eta)=\partial_Q\bigl(\Xi_{A^{\mathrm{quo}}}^{n-1}(\eta)\bigr).$
    Moreover, every class of $H_K^n(G;A)$ is of the form
    $\partial_K\eta$.
  \end{proposition}

  \begin{proof}
    The first assertion is the compatibility of the morphism of
    $\delta$-functors in Theorem \ref{thm:derived-comparison} with
    connecting homomorphisms. Since $I$ is injective, $  H_K^m(G;I)=0
    \text{ for }m\ge2.$
    The long exact sequence in equivariant cohomology therefore shows
    that $H_K^{n-1}(G;A^{\mathrm{quo}})  \longrightarrow H_K^n(G;A)$
    is surjective for every $n\ge2$.
  \end{proof}

 \begin{remark}
 	Let $F$ be a degree-three Whitehead cocycle with coefficients
 	in $A$. Choose an exact sequence
 	$$
 	0\longrightarrow A\xrightarrow{\iota}I
 	\longrightarrow A^{\mathrm{quo}}\longrightarrow0
 	$$
 	in $\mathrm{Mod}_{G,K}$ with $I$ injective.
 	Since $H_K^3(G;I)=0$, choose
 	$(c,e)\in W_K^2(G;I)$ with $D(c,e)=\iota F$,
 	and obtain $d$ from $e$ using
 	\eqref{eq:whitehead-defect-coordinates}.
 	
 	Modulo $A$, the pair $(\bar c,\bar d)$ is an equivariant
 	extension cocycle. The $I$-valued cochain $\Sigma_{c,d}$
 	defined by \eqref{eq:family-cocycle} lifts
 	$\Sigma_{\bar c,\bar d}$, so its coboundary is $A$-valued.
 	Compatibility with connecting homomorphisms gives
 	$$
 	\Xi_{\rho,u_A}^{\,3}[F]=[\delta_Q\Sigma_{c,d}].
 	$$
 \end{remark}

  \medskip
\subsection{An all-degree comparison for strictly invariant cochains}
\label{subsec:nosaka-all-degree}

The preceding construction gives an all-degree comparison from the
full equivariant cohomology of groups with operators. We now consider
an abelian group with a group action and restrict to the strictly
invariant cochains described in \eqref{eq:nosaka-strict-equivariance}.
This permits an explicit extension of Nosaka's
cubical construction \cite{MR3084434} to nontrivial module coefficients. We prove that this explicit comparison agrees with the
derived comparison after the canonical map from strict
cohomology to the full equivariant theory, for every
operator group $K$. We then give sufficient conditions
under which the canonical map is an isomorphism.

Let $M$ be a right $\Z[K]$-module, regarded as an
additive abelian group, and write $m^k:=m\cdot k
\text{ for } m\in M,\ k\in K.$
Thus the right action of $K$ is by group automorphisms:
$$
(m+n)^k=m^k+n^k,
\qquad
(m^k)^\ell=m^{k\ell},
\qquad
m^{1_K}=m.
$$
Let $B$ be a left $M$-module equipped with a left
$K$-action $u\colon K\to\operatorname{Aut}(B)$ satisfying
\begin{equation}\label{eq:nosaka-semilinear-all}
  u_k(m\cdot b)=m^{k^{-1}}\cdot u_k(b)
  \text{ for } m\in M,\ b\in B,\ k\in K.
\end{equation}
The corresponding left action of $K$ on $M$ is $\rho_k(m):=m^{k^{-1}}.$
The associated quandle is
$$
X=M\times K,\qquad
(a,g)*(b,h)=\bigl((a-b)^h+b,h^{-1}gh\bigr).
$$
By the family construction of Theorem \ref{thm:family-comparison},
$X$ carries the homogeneous Beck module $\cB_{M,K,B}$
with constant fibre $B$ and structure maps
\begin{align}
  \alpha_{(a,g),(b,h)}(v)
  &=u_{h^{-1}}(v),
  \label{eq:nosaka-all-alpha}\\
  \beta_{(a,g),(b,h)}(v)
  &=(a-b)^h\cdot
  \bigl(v-u_{h^{-1}}(v)\bigr).
  \label{eq:nosaka-all-beta}
\end{align}
Under $\rho_k(m)=m\cdot k^{-1}$, we have
$X=X_\rho$ and
$\mathcal B_{M,K,B}=\mathcal A_{\rho,u_B}$.
We use these identifications when comparing the cubical maps
with $\Xi_{\rho,u_B}^{\,\bullet}$.

For $n\geq1$, let $C_{\mathrm{gp}}^n(M;B)^K$ denote the
group of normalized $n$-cochains $f\colon M^n\to B$
satisfying
\begin{equation}\label{eq:nosaka-strict-equivariance}
  f(m_1^k,\ldots,m_n^k)
  =u_{k^{-1}}f(m_1,\ldots,m_n)
  \qquad(k\in K).
\end{equation}
We use the differential $\delta_G$ of
\eqref{eq:group-differential}, with the group law of $M$
written additively. We retain the notation $\delta_G$
for the differential in this underlying group direction.
Condition \eqref{eq:nosaka-semilinear-all} ensures that it
preserves \eqref{eq:nosaka-strict-equivariance}.
Thus the groups $C_{\mathrm{gp}}^n(M;B)^K$ form a cochain
complex.

We use $H_{\mathrm{str},K}^n(M;B)$ as defined in
\eqref{eq:strict-cohomology}, with
$\rho_k(m)=m\cdot k^{-1}$.
This is the cohomology of strictly invariant positive group cochains;
the full operator-group theory also contains the positive
$K$-direction terms of \eqref{eq:whitehead-bicomplex}.

We now define the comparison maps. For
$q_i=(a_i,g_i)\in X$, $1\leq i\leq n$, put
\begin{equation}\label{eq:nosaka-U}
  U_i=a_i-a_{i+1}\quad(1\leq i<n),
  \qquad U_n=a_n.
\end{equation}
For
$\epsilon=(0,\epsilon_2,\ldots,\epsilon_n)
\in\{0\}\times\{0,1\}^{n-1}$, define
\begin{equation}\label{eq:nosaka-gamma}
  \gamma_i(\epsilon)=  g_{i+1}^{\epsilon_{i+1}}\cdots  g_n^{\epsilon_n}
  \quad(1\leq i<n),\qquad  \gamma_n(\epsilon)=1.
\end{equation}
For $\mathbf q=(q_1,\ldots,q_n)$, put
$\kappa_n(\mathbf q):=g_2\cdots g_n$, with
$\kappa_1(\mathbf q):=1_K$, and abbreviate
$\kappa=\kappa_n(\mathbf q)$.
All products are taken in the indicated order, and
empty products are equal to $1$.

For $f\in C_{\mathrm{gp}}^n(M;B)^K$, define
$\mathcal N_n f\colon X^n\to B$ by
\begin{equation}\label{eq:nosaka-general-cochain-map}
  \begin{aligned}
    (\mathcal N_n f)(q_1,\ldots,q_n)
      ={}(-1)^{\binom n2}
       \sum_{\epsilon_2=0}^{1}\cdots\sum_{\epsilon_n=0}^{1}
       (-1)^{\epsilon_2+\cdots+\epsilon_n}
      \cdot u_{\kappa^{-1}\gamma_1(\epsilon)}
       f\bigl(U_1^{\gamma_1(\epsilon)},\ldots,
               U_n^{\gamma_n(\epsilon)}\bigr).
  \end{aligned}
\end{equation}
When the coefficient module needs to be displayed, we write
$\mathcal N_{n,B}$ for $\mathcal N_n$ with coefficients in $B$.
The coefficient automorphism
$u_{\kappa^{-1}\gamma_1(\epsilon)}$ accounts for the
$K$-action on $B$. When this action is trivial,
the formula reduces, up to the displayed sign,
to Nosaka's alternating cubical formula \cite[\S 3, equation (3)]{MR3084434}.

\begin{remark}\label{rem:IK-specialization}
	Suppose that both $M$ and $K$ act trivially on $B$, that
	$K=\langle t\rangle$, and that $Y=M\times\{t\}$ is connected.
	Let $i\colon Y\hookrightarrow M\times K$.
	Under the adjacent-difference identification of the source
	complexes and the sign conversion
	$S_n=(-1)^{\binom{n+1}{2}}\operatorname{id}$,
	the restricted comparison $i^*\mathcal N^n$ agrees with the
	ordinary Inoue--Kabaya comparison of
	\cite[(3.3)]{Nosaka2026IK}.
	The signed terminal-cone and initial-cone constructions are
	chain homotopic. See \cite[Theorem~3.3]{Nosaka2026IK}
	for the topological interpretation through the shadow
	comparison and the rack--shadow degree shift, and
	\cite[Theorem~2.1]{Nosaka2026Loop} for the underlying
	loop-space model of the covering monoid.
\end{remark}

\begin{theorem}
  \label{thm:strict-invariant-cube}
  For every $n\geq1$, the maps
  \eqref{eq:nosaka-general-cochain-map} satisfy
  \begin{equation}\label{eq:nosaka-cochain-identity}
    \delta_Q^n\mathcal N_n
    =
    \mathcal N_{n+1}\delta_G^n,
  \end{equation}
  where $\delta_Q$ is the generalized quandle
  differential associated with $\cB_{M,K,B}$.
  The maps are natural in the compatible coefficient module.
  Consequently, they induce natural homomorphisms
  \begin{equation}\label{eq:nosaka-all-degree-map}
    \mathcal N_{M,K,B}^n\colon
    H_{\mathrm{str},K}^n(M;B)
    \longrightarrow
    H_{Q,+}^n(X;\cB_{M,K,B}),
    \qquad n\geq1.
  \end{equation}
\end{theorem}
  \begin{proof}
    Using the difference coordinates $U_i$ and transport
    products $\gamma_i(\epsilon)$ defined above, set
  \begin{equation}\label{eq:unsigned-cubical-map}
    \mathcal U_n:=(-1)^{\binom n2}\mathcal N_n.
  \end{equation}
  Thus $\mathcal U_n$ is the cubical sum in
  \eqref{eq:nosaka-general-cochain-map} with its global sign removed.
    For $n=1$, the sum consists of one term, and all
    empty products are understood to be $1_K$.  We prove
    \begin{equation}\label{eq:unscaled-cube-identity-rigorous}
      (-1)^n\delta_Q^n\mathcal U_n
      =\mathcal U_{n+1}\delta_G^n.
    \end{equation}
    Now fix $\mathbf q=(q_1,\ldots,q_{n+1})$, where $q_i=(a_i,g_i)$.
    Use the difference coordinates and transport words of
    \eqref{eq:nosaka-U} and
    \eqref{eq:nosaka-gamma}, with $n+1$ in place of $n$,
    and put $\kappa=\kappa_{n+1}(\mathbf q)$.
    Expanding \eqref{eq:group-differential} gives
  \begin{align}
  (\mathcal U_{n+1}\delta_G^n f)(\mathbf q)
    &=
    \sum_{\epsilon_2=0}^{1}\cdots
    \sum_{\epsilon_{n+1}=0}^{1}
    (-1)^{\epsilon_2+\cdots+\epsilon_{n+1}}
    u_{\kappa^{-1}\gamma_1(\epsilon)}
    \Bigg\{
    U_1^{\gamma_1(\epsilon)}\cdot
    f\bigl(
    U_2^{\gamma_2(\epsilon)},\ldots,
    U_{n+1}^{\gamma_{n+1}(\epsilon)}
    \bigr)
    \notag\\
    &\qquad+
    \sum_{j=1}^{n}(-1)^j
    f\bigl(
    U_1^{\gamma_1(\epsilon)},\ldots,
    U_j^{\gamma_j(\epsilon)}
    +U_{j+1}^{\gamma_{j+1}(\epsilon)},
    \ldots,
    U_{n+1}^{\gamma_{n+1}(\epsilon)}
    \bigr)
    \notag\\
    &\qquad+
    (-1)^{n+1}
    f\bigl(
    U_1^{\gamma_1(\epsilon)},\ldots,
    U_n^{\gamma_n(\epsilon)}
    \bigr)
    \Bigg\}.
    \label{eq:nosaka-expanded-bar-faces}
  \end{align}
We identify the three types
  of group faces with the terms of
  \eqref{eq:higher-beck-differential}.

  \medskip
  \noindent\textit{The first group face.}
  By the semilinearity condition,
  \begin{align*}
    u_{\kappa^{-1}\gamma_1(\epsilon)}
    \bigl(U_1^{\gamma_1(\epsilon)}\cdot b\bigr)
      ={}U_1^{\gamma_1(\epsilon)
         (\kappa^{-1}\gamma_1(\epsilon))^{-1}}
         \cdot u_{\kappa^{-1}\gamma_1(\epsilon)}(b)=U_1^\kappa\cdot
         u_{\kappa^{-1}\gamma_1(\epsilon)}(b).
  \end{align*}
  Since $  \gamma_1(\epsilon)  =g_2^{\epsilon_2}\gamma_2(\epsilon),  \text{ and }\kappa=g_2g_3\cdots g_{n+1},$
  the two choices $\epsilon_2=0$ and $\epsilon_2=1$
  give
  $$
  u_{(g_3\cdots g_{n+1})^{-1}
    g_2^{-1}\gamma_2(\epsilon)}
  \quad\text{and}\quad
  u_{(g_3\cdots g_{n+1})^{-1}
    \gamma_2(\epsilon)}.
  $$
  The remaining summation over
  $\epsilon_3,\ldots,\epsilon_{n+1}$ is precisely
  the cubical sum defining
  $(\mathcal U_n f)(q_2,\ldots,q_{n+1})$.
  Consequently, the first group face equals
  \begin{align*}
    U_1^\kappa\cdot
    \Bigl(u_{(g_3\cdots g_{n+1})^{-1}g_2^{-1}(g_3\cdots g_{n+1})}  -\id_B  \Bigr)  \cdot (\mathcal U_n f)(q_2,\ldots,q_{n+1}).
  \end{align*}

  Recall that $D_2=q_1*q_3*\cdots*q_{n+1},
  \text{ and }
  E_2=q_2*q_3*\cdots*q_{n+1}.$
  The $K$-coordinate of $E_2$ is
  $(g_3\cdots g_{n+1})^{-1}  g_2(g_3\cdots g_{n+1}),$
  and the difference of the $M$-coordinates
  of $D_2$ and $E_2$ is $  U_1^{g_3\cdots g_{n+1}}.$
  Therefore, by the definition of the Beck-module
  structure map $\beta$,
  \begin{align*}
    \beta_{D_2,E_2}(b)
    ={}&U_1^\kappa\cdot
    \Bigl(
    b-
    u_{(g_3\cdots g_{n+1})^{-1}
      g_2^{-1}(g_3\cdots g_{n+1})}(b)
    \Bigr).
  \end{align*}
  Hence the first group face is
  \begin{equation}\label{eq:nosaka-first-face}
    -\beta_{D_2,E_2}
    (\mathcal U_n f)(q_2,\ldots,q_{n+1}).
  \end{equation}

  \medskip
  \noindent\textit{The internal group faces.}
  Fix $1\le j\le n$ and put $i=j+1$.
  We separate the terms involving $  U_j^{\gamma_j(\epsilon)}+U_{j+1}^{\gamma_{j+1}(\epsilon)}$ according to the value of $\epsilon_i$.

  \textit{Case 1.} Suppose first that $\epsilon_i=0$. Since $  \gamma_j(\epsilon)=\gamma_{j+1}(\epsilon),$
  we have
  $$
  U_j^{\gamma_j(\epsilon)}+U_{j+1}^{\gamma_{j+1}(\epsilon)}=(U_j+U_{j+1})^{\gamma_{j+1}(\epsilon)}.
  $$
  These are exactly the difference coordinates
  of the tuple
  $  \mathbf q_{\widehat i}=(q_1,\ldots,\widehat{q_i},\ldots,q_{n+1})$
  after the corresponding $K$-transports.

  The product of the $K$-coordinates in positions
  $2,\ldots,n$ of $\mathbf q_{\widehat i}$ is $g_2\cdots g_{i-1}g_{i+1}\cdots g_{n+1}.$
  Since
  \begin{align*}
    \kappa^{-1}
    (g_2\cdots g_{i-1}g_{i+1}\cdots g_{n+1})=
    (g_{i+1}\cdots g_{n+1})^{-1}
    g_i^{-1}(g_{i+1}\cdots g_{n+1}),
  \end{align*}
  and the $K$-coordinate of $  E_i=q_i*q_{i+1}*\cdots*q_{n+1}$ is
   $(g_{i+1}\cdots g_{n+1})^{-1}
   g_i(g_{i+1}\cdots g_{n+1}),$
  we obtain
  \begin{align*}
    u_{\kappa^{-1}\gamma_1(\epsilon)}
    ={}&\alpha_{D_i,E_i}\,
    u_{(g_2\cdots g_{i-1}
      g_{i+1}\cdots g_{n+1})^{-1}
      \gamma_1(\epsilon)}.
  \end{align*}
  Here the transport word $\gamma_1(\epsilon)$
  is unchanged because $\epsilon_i=0$.
  Thus summation over the remaining
  $\epsilon$-coordinates gives
  \begin{equation}\label{eq:nosaka-zero-face}
    \alpha_{D_i,E_i}
    (\mathcal U_n f)(\mathbf q_{\widehat i}).
  \end{equation}

  \textit{Case 2.} Now suppose that $\epsilon_i=1$.
  Consider the tuple $\mathbf q_{*i}=(q_1*q_i,\ldots,q_{i-1}*q_i,
  q_{i+1},\ldots,q_{n+1}).$
  Its difference coordinates are $
  U_1^{g_i},\ldots,U_{i-2}^{g_i},~U_{i-1}^{g_i}+U_i, \text{ and } U_{i+1},\ldots,U_{n+1},$
  while its first $i-1$ $K$-coordinates are $g_i^{-1}g_1g_i,\ldots,
  g_i^{-1}g_{i-1}g_i.$

  Using \eqref{eq:nosaka-gamma} and $\epsilon_i=1$,
  the transport words for $\mathbf q_{*i}$ satisfy
  \begin{equation}\label{eq:nosaka-transport-star-face}
    \gamma'_s=
    \begin{cases}
      g_i^{-1}\gamma_s(\epsilon),
      &1\le s<i-1,\\
      \gamma_i(\epsilon),
      &s=i-1,\\
      \gamma_{s+1}(\epsilon),
      &i\le s\le n.
    \end{cases}
  \end{equation}

 The product of the $K$-coordinates in positions
 $2,\ldots,n$ of $\mathbf q_{*i}$ is $\kappa_n(\mathbf q_{*i})=g_i^{-1}\kappa.$
 Moreover, \eqref{eq:nosaka-transport-star-face} gives
 $\gamma'_1=g_i^{-1}\gamma_1(\epsilon)$.
 Consequently, $u_{\kappa_n(\mathbf q_{*i})^{-1}\gamma'_1}= u_{(g_i^{-1}\kappa)^{-1}g_i^{-1}\gamma_1(\epsilon)}= u_{\kappa^{-1}\gamma_1(\epsilon)}.$
 Thus the coefficient transports agree.
  Since $\epsilon_i=1$ contributes a factor
  $-1$, the corresponding part of the
  cubical sum is
  \begin{equation}\label{eq:nosaka-one-face}
    -(\mathcal U_n f)(\mathbf q_{*i}).
  \end{equation}

  Combining \eqref{eq:nosaka-zero-face} and
  \eqref{eq:nosaka-one-face}, and restoring the
  group-face sign $(-1)^j$, the $j$-th internal
  group face equals
  $$
  (-1)^{j+1}
  \Bigl(
  (\mathcal U_n f)(\mathbf q_{*i})
  -
  \alpha_{D_i,E_i}
  (\mathcal U_n f)(\mathbf q_{\widehat i})
  \Bigr),
  \qquad i=j+1.
  $$
  These are precisely the internal summands of
  \eqref{eq:higher-beck-differential}.

  \medskip
  \noindent\textit{The last group face.}
  Fix $\epsilon_2,\ldots,\epsilon_n$ and pair
  the terms corresponding to
  $\epsilon_{n+1}=0$ and $\epsilon_{n+1}=1$.

  For $\epsilon_{n+1}=0$, the arguments of $f$
  in the last group face are $\bigl(  U_1^{\gamma_1(\epsilon)},\ldots,  U_n^{\gamma_n(\epsilon)}\bigr).$
  Changing $\epsilon_{n+1}$ from $0$ to $1$
  replaces each of these arguments by its image
  under the common right action of $g_{n+1}$.
  By \eqref{eq:nosaka-strict-equivariance}, this common right action
  applies $u_{g_{n+1}^{-1}}$ to the value of $f$.
  In the following transport expressions, $\gamma_i(\epsilon)$
  is computed with $\epsilon_{n+1}=0$.

  Since $  \kappa=g_2\cdots g_ng_{n+1},$ the transport operators for the two terms are $u_{g_{n+1}^{-1}(g_2\cdots g_n)^{-1}\gamma_1(\epsilon)}$
  and $u_{g_{n+1}^{-1}(g_2\cdots g_n)^{-1}  \gamma_1(\epsilon)g_{n+1}},$
  respectively. Their transported values agree,
  because
  \begin{align*}
    u_{g_{n+1}^{-1}(g_2\cdots g_n)^{-1}  \gamma_1(\epsilon)g_{n+1}}
    u_{g_{n+1}^{-1}}=  u_{g_{n+1}^{-1}(g_2\cdots g_n)^{-1}\gamma_1(\epsilon)}.
  \end{align*}
  The two summands have opposite signs.
  Therefore the last group face vanishes.

  \medskip
  Combining the first, internal and last
  group-face calculations, we obtain
  \begin{align*}
    (\mathcal U_{n+1}\delta_G^n f)(\mathbf q)
      ={}\sum_{i=2}^{n+1}(-1)^i
        \Bigl((\mathcal U_n f)(\mathbf q_{*i})
          -\alpha_{D_i,E_i}
             (\mathcal U_n f)(\mathbf q_{\widehat i})\Bigr)
        -\beta_{D_2,E_2}
             (\mathcal U_n f)(q_2,\ldots,q_{n+1}).
  \end{align*}
  By \eqref{eq:higher-beck-differential},
  the right-hand side is
  $(-1)^n(\delta_Q^n\mathcal U_n f)(\mathbf q)$.
This proves \eqref{eq:unscaled-cube-identity-rigorous}.

  Finally, since $  \mathcal N_n=(-1)^{\binom n2}\mathcal U_n$
  and $\binom{n+1}{2}=\binom n2+n,$
  we obtain
  \begin{align*}
    \delta_Q^n\mathcal N_n f
      =(-1)^{\binom n2+n}\mathcal U_{n+1}\delta_G^n f
      =(-1)^{\binom{n+1}{2}}\mathcal U_{n+1}\delta_G^n f
       =\mathcal N_{n+1}\delta_G^n f.
  \end{align*}
  This proves the cochain identity.

  If $f$ is normalized and
  $q_i=q_{i+1}$ for some $1\le i<n$,
  then $U_i=0$. Since the right $K$-action
  fixes $0$, every term in the cubical sum
  contains a zero argument of $f$ and therefore
  vanishes. Thus $\mathcal N_n f$ is a normalized
  quandle cochain.

  To check naturality, let $\ell\colon B\to B'$ be a compatible coefficient
homomorphism. Since $\ell u_{B,k}=u_{B',k}\ell$ for every $k\in K$,
\eqref{eq:nosaka-general-cochain-map} gives
$  \mathcal N_{n,B'}(\ell\circ f)=\ell\circ\mathcal N_{n,B}f.$
Thus the cochain maps, and hence their induced homomorphisms on
cohomology, are natural in the compatible coefficient module.
  \end{proof}

 \begin{remark}
 	\label{rem:cubical-degree-two}
 	Let $c\in Z_{\mathrm{gp}}^2(M;B)^K$.
 	By \eqref{eq:nosaka-strict-equivariance}, $(c,0)$ is an
 	equivariant extension-cocycle pair.
 	For $q_1=(a,g)$ and $q_2=(b,h)$,
 	\eqref{eq:nosaka-general-cochain-map} and
 	\eqref{eq:family-cocycle} give
 	\begin{equation}
 		\label{eq:cubical-degree-two-family}
 		\begin{aligned}
 			(\mathcal N_{2,B}c)(q_1,q_2)
 			&=c((a-b)\cdot h,b)-u_{h^{-1}}\bigl(c(a-b,b)\bigr)\\
 			&=\Sigma_{c,0}(q_1,q_2).
 		\end{aligned}
 	\end{equation}
 	This holds for arbitrary compatible coefficient actions.
 	The trivial-coefficient specialization, including its sign,
 	is \eqref{eq:nosaka-sign}.
 \end{remark}

\begin{remark}
	\label{rem:nosaka-degree-one-caution}
	The positive truncations in
	\eqref{eq:positive-group-cohomology} and
	\eqref{eq:positive-quandle-cohomology}
	are essential in degree one.
	For $K=\{1\}$, the quandle $X=M$ is trivial and
	$\alpha=\operatorname{id}_B$, $\beta=0$, so $\delta_Q^1=0$.
	Take $M=B=\mathbb Z$ with $m\cdot b=(-1)^m b$.
	The principal derivation
	$z(m)=(-1)^m-1$ represents zero in
	$H_{\mathrm{gp}}^1(M;B)$, whereas
	$\mathcal N_{1,B}z=z\ne0$ in $H_{Q,+}^1(X;B)$.
	Thus the degree-one comparison must use derivations.
\end{remark}
  
  We now verify that the cubical comparison agrees with the derived
  comparison after passage to full equivariant cohomology.
  The proof uses dimension shifting and
  \eqref{eq:strict-injective-vanishing}.

\begin{proposition}
\label{prop:strict-derived-agreement}
Fix a $K$-group $(G,\rho)$. Suppose that, for every compatible
coefficient module $A$, there is a cochain map
$$
  L_A^\bullet\colon C_{\mathrm{gp}}^{\geq1}(G;A)^K
     \longrightarrow C_{Q,+}^\bullet(X_\rho;\mathcal A_{\rho,u_A}),
$$
natural in $A$, whose degree-one map agrees with $\tau_A$ on
$\operatorname{Der}_K(G,A)$. Then
\begin{equation}\label{eq:general-strict-derived-agreement}
  H^n(L_A^\bullet)=\Xi_{\rho,u_A}^{\,n}\circ j_A^n,
  \qquad n\geq1.
\end{equation}
In particular, if $M$ is a right $\mathbb Z[K]$-module,
$\rho_k(m)=m\cdot k^{-1}$, and $B$ is a compatible coefficient
module, then
\begin{equation}\label{eq:strict-derived-agreement}
  \Xi_{\rho,u_B}^{\,n}\circ j_B^n
   =\mathcal N_{M,K,B}^{\,n},\qquad n\geq1.
\end{equation}
\end{proposition}

\begin{proof}
Write $L_A^n$ for the degree-$n$ cochain map. We prove
\eqref{eq:general-strict-derived-agreement} by induction on $n$,
simultaneously for all compatible coefficient modules.
In degree one both source groups identify with
$\operatorname{Der}_K(G,A)$, the map $j_A^1$ is the identity,
and the assertion follows from $\Xi_{\rho,u_A}^{\,1}=\tau_A$.

Let $n\geq2$ and represent a strict cohomology class by
$f\in C_{\mathrm{gp}}^n(G;A)^K$ with $\delta_G f=0$.
Choose a short exact sequence
\[
  0\longrightarrow A\xrightarrow{\iota}I
    \xrightarrow{\pi}A^{\mathrm{quo}}\longrightarrow0
\]
with $I$ injective in $\mathrm{Mod}_{G,K}$.
By \eqref{eq:strict-injective-vanishing}, there is a normalized
strictly invariant cochain
$v\in C_{\mathrm{gp}}^{n-1}(G;I)^K$ with
$\delta_Gv=\iota f$.
Its reduction $\bar v=\pi v$ is a strict cocycle with values in
$A^{\mathrm{quo}}$.
Since $\delta_Kv=0$, its Whitehead differential is $\iota f$.
Consequently, $j_A^n[f]=\partial_K\bigl(j_{A^{\mathrm{quo}}}^{n-1}[\bar v]\bigr).$
Naturality and the cochain identity give
$$
  \delta_Q(L_I^{n-1}v)=L_I^n(\delta_Gv)=\iota L_A^n f,
  \qquad
  \pi L_I^{n-1}v=L_{A^{\mathrm{quo}}}^{n-1}\bar v.
$$
Hence
$H^n(L_A^\bullet)[f]=\partial_Q\bigl(H^{n-1}(L_{A^{\mathrm{quo}}}^\bullet)[\bar v]\bigr).$
Using compatibility of $\Xi$ with connecting homomorphisms and
the induction hypothesis now yields
\begin{align*}
  \Xi_A^n j_A^n[f]=\partial_Q\bigl(
       \Xi_{A^{\mathrm{quo}}}^{n-1}
       j_{A^{\mathrm{quo}}}^{n-1}[\bar v]\bigr)=\partial_Q\bigl(
       H^{n-1}(L_{A^{\mathrm{quo}}}^\bullet)[\bar v]\bigr)
     =H^n(L_A^\bullet)[f],
\end{align*}
This proves the general assertion.

For $G=M$, the maps $L_B^n=\mathcal N_{n,B}$ satisfy the
hypotheses by Theorem~\ref{thm:strict-invariant-cube}, and
$(\mathcal N_{1,B}z)(a,g)=z(a)=\tau_B(z)(a,g)$.
This proves \eqref{eq:strict-derived-agreement}.
\end{proof}

\begin{corollary}
  \label{cor:finite-operator-comparison}
  Let $K$ be a finite group and let $R$ be a commutative
  ring in which $|K|$ is invertible.
  Suppose that $M$ is a right $\mathbb Z[K]$-module and
  that $B$ is a compatible $R$-linear $M$- and $K$-module.
  Put $\rho_k(m):=m\cdot k^{-1}.$
  Then the canonical homomorphism $j_B^n$ of
  \eqref{eq:strict-to-whitehead}
  is an isomorphism for every $n\geq1$.
  Under this identification, the cubical comparison agrees
  with the derived comparison by
  \eqref{eq:strict-derived-agreement}.
\end{corollary}

\begin{proof}
Using \eqref{eq:whitehead-identification}, the vertical-first
spectral sequence of \eqref{eq:whitehead-bicomplex} is
$$
  E_1^{p,q} =H_{\mathrm{gp}}^q\!\left(K;C_{\mathrm{gp}}^{p+1}(M;B)\right)
   \Longrightarrow H_K^{p+q+1}(M;B),\qquad p,q\geq0.
$$
Since $K$ is finite and $|K|$ is invertible in $R$, taking
$K$-invariants of $R[K]$-modules is exact. Thus $E_1^{p,q}=0$
for $q>0$. The row $q=0$ is the strictly invariant group-cochain
complex with the shift in \eqref{eq:whitehead-total}. Its inclusion
therefore induces the isomorphisms $j_B^n$ for every $n\geq1$.
The agreement assertion follows from
\eqref{eq:strict-derived-agreement}.
\end{proof}

\begin{remark}\label{rem:IK-degree-two}
	Under the hypotheses of Remark~\ref{rem:IK-specialization},
	suppose further that $K$ is finite and multiplication by
	$|K|$ is invertible on $B$.
	Then \cite[Theorem~4.4]{Nosaka2026IK} and the universal
	coefficient theorem imply that
	$$
	i^*\mathcal N^2\colon
	H_{\mathrm{str},K}^2(M;B)
	\xrightarrow{\;\cong\;} H_Q^2(Y;B).
	$$
	Since $i^*\Xi^2\circ j_B^2=i^*\mathcal N^2$ and $j_B^2$
	is an isomorphism under these hypotheses, the restricted
	derived comparison $i^*\Xi^2$ is also an isomorphism.
\end{remark}

    \medskip

\begin{ack}
	The author gratefully acknowledges the Indian Institute of Science
	Education and Research (IISER) Tirupati, where part of this work
	was carried out. The author thanks Professor Mahender Singh
	for discussions that motivated this work and for his constructive
	comments and suggestions that helped improve the manuscript. The author is also grateful to Takefumi Nosaka for his helpful
	comments and for pointing out the connections discussed in
	Remarks~\ref{rem:IK-specialization} and~\ref{rem:IK-degree-two}.
\end{ack}
    \medskip
    
    \paragraph{\textbf{AI Declaration}} All original mathematical results and their proofs were developed by the author. LLM-based tools were used only for language refinement and to assist in rechecking the mathematical arguments for potential errors or inconsistencies. The author carefully reviewed the feedback and the final manuscript and takes full responsibility for its content.

\end{document}